\documentclass[12pt,dvipsnames]{amsart}
\usepackage{amsmath,amssymb,mathtools,verbatim,psfrag}
\usepackage{mathdots,nccmath}
\usepackage[T1]{fontenc}
\usepackage[colorlinks=true]{hyperref}
\usepackage[utf8]{inputenc}
\usepackage[sc]{mathpazo}
\usepackage{pstricks}
\usepackage[margin = 2.5cm]{geometry}
\usepackage[llbracket,rrbracket]{stmaryrd}
\SetSymbolFont{stmry}{bold}{U}{stmry}{m}{n}
\usepackage{tikz}
\usepackage{ytableau}
\usepackage{color}
\usepackage{MnSymbol}
\usepackage{graphics}
\usepackage{graphicx}
\usepackage{nicematrix}
\usepackage{scalerel}
\newsavebox{\hallbox}
\newlength{\hallheight}

\usepackage{enumitem}
\usepackage[normalem]{ulem}
\newtheorem{theorem}{Theorem}

\newtheorem{prop}[theorem]{Proposition}
\newtheorem{cor}[theorem]{Corollary}
\newtheorem{lemma}[theorem]{Lemma}

\theoremstyle{definition}

\newcommand{\boldk}{\boldsymbol{k}}

\let\le\relax
\newcommand{\le}{\leqslant}
\let\ge\relax
\newcommand{\ge}{\geqslant}

\newcommand{\x}{{\bf x}}

\DeclareMathOperator{\ct}{CT}

\DeclareMathOperator{\sgn}{sgn}

\DeclareMathOperator*{\pf}{Pf}

\usepackage{enumitem}

\newcommand{\asym}{\mathbf{ASym}}

\newcommand{\sym}{\mathbf{Sym}}

\usepackage{bbm}

\newmuskip\pFqskip
\mathchardef\pFcomma=\mathcode`, % keep a copy of the comma

\graphicspath{{DSASMfigs/}}

\title[Bounded Littlewood identity for Robbins polynomials]{Bounded Littlewood identity for Robbins polynomials and the equinumerosity of $(m,n,n)$-Gog triangles and $(m,n,n)$-Magog triangles}

\author{Ilse Fischer and Hans H\"ongesberg}
\thanks{I.~Fischer acknowledges support from the Austrian Science Fund (FWF)
grant~10.55776/F1002. H.~H\"ongesberg acknowledges support from the FWF
grant~10.55776/J4810.}

\begin{document}

\begin{abstract}
We prove a bounded Littlewood identity for modified Robbins polynomials at
$(u,v,w)=(1,1,-1)$. For these parameters, Robbins polynomials are generating functions for 
monotone triangles with prescribed bottom row. The bounded Littlewood identity expresses the sum over bottom rows
$0\le k_1<\cdots<k_n\le m+n-1$ in terms of the unbounded sum and a Pfaffian
with entries of a novel form. The $(i,j)$-entry  depends
antisymmetrically on $x_i$ and $x_j$ and symmetrically on all the remaining
$x_k$'s. At $x_1=\cdots=x_n=1$, the bounded sum counts $(m,n,n)$-Gog
triangles. As an application, we prove that this specialization agrees with a
Pfaffian that gives the number of $(m,n,n)$-Magog triangles through lattice path counting, thereby settling the case $n=k$ of a  conjecture of Krattenthaler from 1996. 
\end{abstract}

\maketitle

\section{Introduction}
\label{sec:introduction}

The classical Littlewood identity for the sum of Schur polynomials in
$\mathbf x=(x_1,\ldots,x_n)$ over all partitions with at most $n$ parts reads
\begin{equation*}
\sum_{\lambda_1\ge\cdots\ge\lambda_n\ge0}s_\lambda(\mathbf x)
=\prod_{i=1}^n\frac1{1-x_i}\prod_{1\le i<j\le n}\frac1{1-x_ix_j}.
\end{equation*}
Schur posed this identity as a problem in 1918~\cite{Sch18}.
Littlewood~\cite[p.~238]{Lit50} recorded it together with two variants,
one for partitions with even row lengths and one for partitions with
even column lengths.

The identity follows combinatorially from the same bijection as the Cauchy
identity. Namely, the Robinson--Schensted--Knuth
correspondence sends a pair of
semistandard Young tableaux of the same shape
to a matrix of nonnegative integers. Transposing the matrix interchanges the
tableaux~\cite[Theorem~3]{Knu70}. Thus symmetric matrices of nonnegative integers
correspond to pairs of equal tableaux, hence to single semistandard Young tableaux.
To obtain the Littlewood identity from this note that, on the one hand, Schur polynomials are a generating function of semistandard Young tableaux, and, on the other hand, the right-hand side of the Littlewood identity is a generating function of symmetric matrices.

If we bound the largest part $\lambda_1$ of the partition by an integer $m$, the diagrams fit in a rectangle
with $n$ rows and $m$ columns. Macdonald's bounded Littlewood
identity~\cite[Chapter~I, \S5, Example~16]{Mac95} reads
\begin{equation}\label{eqn:macdonald-bounded}
\sum_{m\ge\lambda_1\ge\cdots\ge\lambda_n\ge0}s_\lambda(\mathbf x)
=\frac{\det_{1\le i,j\le n}[x_i^{j-1}-x_i^{m+2n-j}]}
 {\displaystyle\prod_{i=1}^n(1-x_i)
  \prod_{1\le i<j\le n}(x_j-x_i)(1-x_ix_j)}.
\end{equation}
As $m\to\infty$, the numerator converges to
$\det[x_i^{j-1}]=\prod_{i<j}(x_j-x_i)$ in the sense of formal power series,
and we recover the unbounded identity. For finite $m$, setting $x_i=z^{2i-1}$
gives MacMahon's generating function for symmetric plane partitions in an
$n\times n\times m$ box, where the exponent of $z$ is the number of unit cubes
in the plane partition~\cite[Chapter~I, \S5, Example~17]{Mac95}.

\subsection{Bounded Littlewood identities for Robbins polynomials}

Recently, the first author obtained a two-parameter deformation of the bounded Schur
sum~\cite{Fis22}. Its unbounded limit specializes to the Littlewood-type
identities used to enumerate alternating sign
triangles~\cite{Fis19} and trapezoids~\cite{Fis19Trap,Hon22}.
Gangl used the bounded identity to prove the equinumerosity between
alternating sign pentagons and Magog pentagons~\cite{gangl}.

In this paper we consider the corresponding sums for the modified Robbins
polynomials introduced in~\cite[Sections~2 and~3]{FH2026}. For strictly
increasing bottom rows, they are obtained by dividing the generating
function for arrowed monotone triangles in~\cite[Theorem~2.2]{FS23} by
$\prod_{i=1}^n(ux_i+v/x_i+w)$, as in~\eqref{eqn:rob}.
They generalize the Schur polynomials and are generating functions for
monotone triangles with downward arrows and prescribed bottom row
$\boldk=(k_1,\ldots,k_n)$, see Section~\ref{sec:gog-magog-triangles}. 
They depend on three additional parameters $u,v,w$,
and the most interesting specialization is $u=v=1$ and $w=-1$.
As we also explain in Section~\ref{sec:gog-magog-triangles}, this specialization gives generating functions
for alternating sign matrices of order $n$ when the bottom row is $(1,\ldots,n)$.
In the current paper we restrict attention to this specialization and write $R^*_{\boldk}(\mathbf x)$
for $R^*_{\boldk}(\mathbf x;1,1,-1)$, where $R^*_{\boldk}(\mathbf x;u,v,w)$
denotes the modified Robbins polynomial with bottom row $\boldk$.
At $x_1=\cdots=x_n=1$ each such matrix contributes~$1$.
The two sums we consider are
\begin{equation}
\label{eqn:UGamma}
\mathcal U(\mathbf x)=\sum_{0\le k_1<\cdots<k_n}R^*_{\boldk}(\mathbf x),
\qquad
\Gamma_m(\mathbf x)=
\sum_{0\le k_1<\cdots<k_n\le m+n-1}R^*_{\boldk}(\mathbf x).
\end{equation}
For $m=0$ the
bounded sum consists of a single term, so
$\Gamma_0(\mathbf x)=R^*_{(0,1,\ldots,n-1)}(\mathbf x)$. The following
unbounded identity is the case $w=-1$ of our earlier
result~\cite[Theorem~1.1]{FH2026}. We use $\chi_{\mathrm{even}}(n)$, equal to $1$ for
even $n$ and $0$ for odd $n$, and write
\begin{equation}\label{rdefinition}
\pi(x,y)=x+y-xy,\qquad \rho(x,y)=\frac{y-x}{(1-xy)(x+y-xy)}.
\end{equation}

\begin{theorem}\label{unboundedlittlewoodtheorem}
For every integer $n\ge1$, we have
\begin{equation*}
\mathcal U(\mathbf x)=
\prod\limits_{i=1}^n\frac1{1-x_i}
\prod\limits_{1\le i<j\le n}\frac{\pi(x_i,x_j)}{x_j-x_i}
\pf_{\chi_{\mathrm{even}}(n)\le i<j\le n}
\left[\begin{cases}
1,&i=0,\\
\rho(x_i,x_j),&i\ge1
\end{cases}\right].
\end{equation*}
\end{theorem}

We now impose the upper bound $k_n\le m+n-1$. Our first main result
expresses the bounded sum in terms of the unbounded sum.
Let $\chi_{\mathrm{odd}}(n)$ be $1$ for odd $n$ and $0$ for even $n$.

\begin{theorem}\label{independentlittlewoodtheorem}
Let $m\ge0$ and $n\ge1$ be integers. For $1\le i<j\le n+1$, set
\begin{equation}
\label{eqn:gamma}
\gamma_{ij}^{(m)}=\frac{x_j-x_i}{1-x_ix_j}\left(1-
 \frac{(x_ix_j)^{m+2n-1}\mathcal U(x_1,\ldots,\widehat{x_i},\ldots,\widehat{x_j},\ldots,x_{n+1})}
 {(1-x_i)(1-x_j)(1-x_ix_j)\mathcal U(x_1,\ldots,x_{n+1})}
 \prod_{\substack{1\le k,l\le n+1\\l\in\{i,j\},\,k\notin\{i,j\}}}
 \frac{\pi(x_l^{-1},x_k)}{1-x_lx_k}\right),
\end{equation}
where the hats indicate omitted variables. Set $\gamma_{0j}^{(m)}=1$
for $1\le j\le n+1$ and complete the matrix by skew-symmetry. Then
\begin{equation}\label{independentlittlewood}
\Gamma_m(\mathbf x)
=\mathcal U(\mathbf x)
 \prod_{1\le i<j\le n}\frac{1-x_ix_j}{x_j-x_i}
 \left.\pf_{\chi_{\mathrm{odd}}(n)\le i<j\le n+1}
 \bigl[\gamma_{ij}^{(m)}\bigr]
 \right|_{x_{n+1}=1},
\end{equation}
where the fraction in the entry is reduced before setting $x_{n+1}=1$.
\end{theorem}

The factor $1-x_ix_j$ cancels from the denominator of
$\gamma_{ij}^{(m)}$, as shown in
Section~\ref{sec:unboundednumerator}.

Note that the entries in \eqref{eqn:gamma} have an unusual form
\begin{equation}
\label{eqn:S}
\left.\gamma_{ij}^{(m)}\right|_{x_{n+1}=1}
=\mathcal S\bigl(x_i,x_j;\,x_1,\ldots,\widehat{x_i},\ldots,
                    \widehat{x_j},\ldots,x_n\bigr),
\end{equation}
where $\mathcal S$ is antisymmetric in its first two arguments and symmetric
in the $n-2$ arguments after the semicolon. Before discussing this unusual
form and its relation to earlier work, we briefly review bounded and unbounded
Littlewood identities.

\bigskip

\textbf{Historical overview.} The left-hand side of
\eqref{eqn:macdonald-bounded} sums over all partitions contained in an
$n\times m$ rectangle. Related bounded Littlewood identities impose parity conditions on
the indexing partitions.
The D\'esarm\'enien--Proctor--Stembridge identity~\cite{Des86,Pro90,Ste90HL}
gives a bounded version of~\eqref{eqn:macdonald-bounded} for partitions with
even row lengths.
For~even~$m$, applying MacMahon's specialization $x_i=z^{2i-1}$ to this
identity gives the generating function for symmetric plane partitions in the
$n\times n\times m$ box with all main diagonal entries
even (see~\cite[Theorem~1 (CYH)]{Pro90} and~\cite[Corollary~4.3(b)]{Ste90HL}).
A formula for the bounded Schur sum over partitions with even column lengths
follows from a result of Bracken and Green~\cite[p.~356]{BG72}.
Huh, Kim, Krattenthaler and Okada~\cite[Theorems~1.3, 1.5 and~1.6]{HKKO26}
refine these  identities by prescribing the number of
odd rows or columns, respectively. 

One can also replace the Schur polynomials in the bounded sum by more general
symmetric polynomials, such as Hall--Littlewood polynomials or Macdonald
polynomials, and multiply the summands by various weights.
Macdonald gave a bounded Littlewood identity for Hall--Littlewood
polynomials~\cite[Chapter~III, \S5, Example~5]{Mac95}.
Stembridge evaluated the sum over partitions with even row lengths and used
it to prove the Rogers--Ramanujan identities~\cite[Theorem~1.2 and Corollary~1.5(c), (d)]{Ste90HL}.
Jouhet and Zeng~\cite[(7)]{JZ05} evaluated a weighted sum over partitions
with even column lengths.
Rains and Warnaar~\cite[Theorems~4.1, 4.3 and~4.4]{RW21} express weighted sums
of Macdonald polynomials over bounded partitions in terms of rectangular
Macdonald--Koornwinder polynomials.

We mention two further examples of bounded Littlewood identities where
Schur functions are replaced by other symmetric functions.
Huh, Kim, Krattenthaler and Okada give affine bounded Littlewood
identities for cylindric Schur functions~\cite[Theorem~3.1]{HKKO25cyl}.
Yeliussizov expresses the sum of dual stable Grothendieck polynomials over
partitions in a rectangle as the Schur polynomial of that rectangle,
evaluated at the original variables with one extra $1$ for each
row~\cite[Corollary~3.6]{Yel21corners}.
The sum is also the generating function of plane partitions in a box, with the exponent of
$x_i$ counting the columns containing $i$~\cite[Definition~3.1 and~(13)]{Yel21corners}. 

\medskip

\emph{Unbounded identities with a Pfaffian.}
The Pfaffian in Theorem~\ref{unboundedlittlewoodtheorem} made it harder
to find a bounded analogue. For the unbounded counterparts of the 
identities discussed above, the right-hand side factors into rational functions of one or two variables. Only in the
refinements of Huh, Kim, Krattenthaler and Okada, fixing $k$ odd rows
or columns adds also the factor $e_k(\mathbf x)$ or $h_k(\mathbf x)$,
respectively, to the corresponding unbounded product on the right-hand side.

We summarize several other unbounded Littlewood identities for which a Pfaffian
remains on the right-hand side. Sundquist~\cite[Theorem~4.2]{Sun94}
obtained one for the sum of Schur polynomials over partitions whose
rows and columns all have even length. Ishikawa~\cite[Theorem~2.1]{Ish08Stanley}
sums Schur polynomials with a four-parameter weight.
Ishikawa and Zeng~\cite[Theorem~5.1]{IZ09} use the same weight with
an additional factor for the length in a sum of Schur
$P$-polynomials over strict partitions. For Hall--Littlewood polynomials,
Betea, Wheeler and Zinn-Justin~\cite[(60), Theorem~7]{BWZJ15}
proved a one-parameter refinement of the identity for partitions with even
column lengths, as conjectured by Ole Warnaar in a private communication. Wheeler and
Zinn-Justin~\cite[Remark~9]{WZJ16} give a Pfaffian for the sum of
symplectic characters over partitions with even column lengths, weighted by
$z^{|\lambda|/2}$. In each of these identities, the right-hand side is a
Pfaffian multiplied by a prefactor. As in Theorem~\ref{unboundedlittlewoodtheorem},
the $(i,j)$-entry for $1\le i<j$ is a rational function of $x_i$ and $x_j$ alone in all these cases.

Finding bounded analogues of these identities appears to be difficult in
general. We found explicit bounded  formulas in the literature for
two of them.
A bounded version of Sundquist's identity follows from the Schur sum of
Serebryakov and Simm~\cite[Lemma~3.2]{SS25} by taking
$f(\ell)=\mathbf{1}_{\{\ell\text{ even}\}}$. Ishikawa and Zeng give a bounded Pfaffian
for their weighted sum of Schur $P$-polynomials~\cite[Corollary~5.6]{IZ09}.
Rains and Warnaar~\cite[Section~6.3, Open Problem~4]{RW21} ask for
bounded analogues of two further unbounded identities of this type, one for Schur
polynomials weighted by the numbers of odd rows and odd columns and one
for a refined sum of Macdonald polynomials over partitions with even column
lengths.

\medskip

\emph{The new form of the Pfaffian entries in Theorem~\ref{independentlittlewoodtheorem}.}
In Macdonald's bounded Schur
identity, and also in the first author's bounded identity related to
alternating sign triangles and trapezoids~\cite[(1.7)]{Fis22}, row $i$ of the determinant
depends only on $x_i$. 
In both bounded formulas mentioned in the previous paragraph, the right-hand side is expressed in terms of a Pfaffian, with entries that are expressed by an antisymmetric rational function of 
$x_i$ and $x_j$ alone.
The form of the corresponding entry in Theorem~\ref{independentlittlewoodtheorem} is different as 
already pointed out in \eqref{eqn:S}, as it
also depends on the remaining variables, in a symmetric way.
Another difference is that in the two examples, 
the summands in these bounded examples 
are expressible in terms of determinants and Pfaffians.
For the modified Robbins summands $R^*_{\boldk}(\mathbf x)$ of
Theorem~\ref{independentlittlewoodtheorem}, the summand is more involved as it is only expressed in terms of an antisymmetrizer, see \eqref{eqn:rob}.

Okada's
bounded sum of intermediate symplectic characters gives the only example we found for which the right-hand side is 
somewhat
closer to ours~\cite[Definition~3.6 and Proposition~3.7]{Oka21}.
For $1\le i<j\le k$ the $(i,j)$-entry depends on $x_i,x_j$ and on
$x_{k+1},\ldots,x_n$. The latter list is fixed as $i,j$ vary. In
Theorem~\ref{independentlittlewoodtheorem} it is precisely the list
left over after deleting $x_i,x_j$.

\subsection{Gog and Magog triangles}
\label{sec:gog-magog-triangles}

To explain what our bounded identity counts when $x_1=\cdots=x_n=1$,
we start with alternating sign matrices and monotone triangles. An
\emph{alternating sign matrix} (ASM) of order $n$ is an $n\times n$
matrix with entries in $\{0,1,-1\}$ in which the nonzero entries in
each row and each column alternate in sign, beginning and ending with
$1$. For example, 
\[
\begin{pmatrix}
 0 &  0 &  0 &  1 &  0 &  0 \\
 0 &  1 &  0 & -1 &  1 &  0 \\
 1 & -1 &  0 &  1 & -1 &  1 \\
 0 &  1 &  0 & -1 &  1 &  0 \\
 0 &  0 &  0 &  1 &  0 &  0 \\
 0 &  0 &  1 &  0 &  0 &  0
\end{pmatrix}
\]
is a $6 \times 6$ ASM.
A \emph{monotone triangle}  is
a triangular array of integers $(a_{i,j})_{1\le j\le i\le n}$ of the form
\begin{equation*}
\begin{array}{@{}*{9}{c}@{}}
    &&&& a_{1,1} \\
    &&& a_{2,1} && a_{2,2} \\
    && \iddots && \vdots && \ddots \\
    & a_{n-1,1} && a_{n-1,2} && \cdots && a_{n-1,n-1} \\
    a_{n,1} && a_{n,2} && \cdots && a_{n,n-1} && a_{n,n}
\end{array},
\end{equation*}
where the entries increase 
weakly along the northeast and 
southeast diagonals, that is 
$a_{i+1,j}\le a_{i,j}\le a_{i+1,j+1}$ for $1\le j\le i<n$, 
and strictly along rows. An example of a monotone triangle is 
\begin{equation*}
\begin{array}{@{}*{11}{c}@{}}
    &&&&& 4 \\
    &&&& 2 && 5 \\
    &&& 1 && 4 && 6 \\
    && 1 && 2 && 5 && 6 \\
    & 1 && 2 && 4 && 5 && 6 \\
    1 && 2 && 3 && 4 && 5 && 6
\end{array}.
\end{equation*}

The ASMs of order $n$ correspond to the monotone triangles with
bottom row $(1,\ldots,n)$. In order to pass from ASMs to 
monotone triangles, add to each entry of the ASM all the entries that are in the same column above it. One obtains a matrix with $0$'s and $1$'s. Then record row by row the positions of the $1$'s to obtain the monotone triangle. The monotone triangle above was obtained from the ASM displayed at the beginning of this section that way.

\medskip

The Robbins polynomials arose in the study of ASMs and descending
plane partitions by the first author and
Schreier-Aigner~\cite[Theorem~2.2]{FS23}. For strictly increasing
$\boldk$, the ordinary Robbins polynomial $R_{\boldk}(\mathbf x;0,u,v,w)$
enumerates monotone triangles with bottom row $\boldk$ in which each entry
carries a decoration of certain types of upward arrows. An arrow may point to an upper neighbour
only if the two entries differ. The modified Robbins polynomial~\cite[Section~3]{FH2026} is given by
\begin{equation}
\label{eqn:rob}
R^*_{\boldk}(\mathbf x;u,v,w)
=\frac{R_{\boldk}(\mathbf x;0,u,v,w)}{\prod_{i=1}^n(ux_i+v/x_i+w)}
=\sym_{\mathbf x}\left[
\prod_{1\le i<j\le n}\frac{ux_ix_j+v+wx_i}{x_j-x_i}
\prod_{i=1}^n x_i^{k_i}\right].
\end{equation}
Here $\sym_{\mathbf x}$ sums over all permutations of $x_1,\ldots,x_n$.
Putting $(u,v,w)=(0,0,1)$ and $k_i=\lambda_{n+1-i}+2i-n-1$ gives the Schur polynomial $s_\lambda(\mathbf x)$~\cite[Proposition~2.2(i)]{FH2026}. 

For the modified polynomial there is a direct model with downward
arrows~\cite[Theorem~3.5]{FH2026}. At every entry above the bottom
row place one of $\swarrow,\downarrow,\searrow$. If the entry equals
a lower neighbouring entry, the arrow must point to that neighbour. If the
entry lies strictly between its two lower neighbours, all three arrows
are allowed. For example, one decoration of the monotone triangle
obtained from the ASM above is
\begin{equation*}
\begin{array}{@{}*{11}{c}@{}}
    &&&&& 4^{\downarrow} \\
    &&&& 2^{\downarrow} && 5^{\downarrow} \\
    &&& \prescript{\swarrow}{}{1} && 4^{\downarrow} && 6^{\searrow} \\
    && \prescript{\swarrow}{}{1} && \prescript{\swarrow}{}{2} && 5^{\searrow} && 6^{\searrow} \\
    & \prescript{\swarrow}{}{1} && \prescript{\swarrow}{}{2} && 4^{\searrow} && 5^{\searrow} && 6^{\searrow} \\
    1 && 2 && 3 && 4 && 5 && 6
\end{array}.
\end{equation*}

The modified polynomial $R^*_{\boldk}(\mathbf x;u,v,w)$
is the sum over these decorated triangles with bottom row $\boldk$
of the weights
\begin{equation*}
u^{\#\searrow} v^{\#\swarrow} w^{\#\downarrow}
\prod_{i=1}^n x_i^{\sum_{j=1}^i a_{i,j}-\sum_{j=1}^{i-1}a_{i-1,j}
+\#\searrow\text{ in row $i-1$ }-\#\swarrow\text{ in row $i-1$}},
\end{equation*}
where row~$0$ is empty. Set $(u,v,w)=(1,1,-1)$ and
$\mathbf x=\mathbf1=(1,\ldots,1)$. A forced arrow has weight $1$.
At an entry strictly between its two lower neighbours the sum of
the three weights is $1-1+1=1$. Hence each undecorated triangle contributes $1$. Thus
\begin{equation*}
R^*_{\boldk}(\mathbf1)=\# \text{ of monotone triangles with bottom row } \boldk.
\end{equation*}
In particular, $R^*_{(1,\ldots,n)}(\mathbf1)$ counts the ASMs of order $n$.

An \emph{$(m,n,n)$-Gog triangle} is a monotone triangle
with bottom row $1\le k_1<\cdots<k_n\le m+n$. 
Adding $1$ to every entry changes the allowed bottom rows
$0\le k_1<\cdots<k_n\le m+n-1$ in \eqref{eqn:UGamma} into all the
bottom rows of $(m,n,n)$-Gog triangles. Hence
\begin{equation*}
\Gamma_m(\mathbf1)=\#\{(m,n,n)\text{-Gog triangles}\}.
\end{equation*}
For $m=0$ the only possible bottom row is $(1,\ldots,n)$.

\medskip

\begin{figure}[!htbp]
  \centering
  \tikzset{pile view/.style={x={(.8660254cm,-.5cm)},
    y={(-.8660254cm,-.5cm)},z={(0cm,1cm)},line width=.28pt,line join=round}}
  \newcommand{\drawexamplepile}{%
    \foreach \heights [count=\a from 0] in {
      {6,6,6,5,4,3},
      {6,6,5,3,3,2},
      {6,5,5,3,3,1},
      {5,3,3,1,1,0},
      {4,3,3,1,0,0},
      {3,2,1,0,0,0}} {
      \foreach \h [count=\b from 0] in \heights {
        \draw[fill=black!13] (\h,\a,\b) -- ++(0,1,0) -- ++(0,0,1)
          -- ++(0,-1,0) -- cycle;
        \draw[fill=black!30] (\a,\h,\b) -- ++(1,0,0) -- ++(0,0,1)
          -- ++(-1,0,0) -- cycle;
        \draw[fill=white] (\a,\b,\h) -- ++(1,0,0) -- ++(0,1,0)
          -- ++(-1,0,0) -- cycle;
      }
    }}
  \newcommand{\examplesector}{(0,0,0) -- (6,6,0) -- (6,3,0) -- cycle}
  \(
  \begin{tikzpicture}[pile view,scale=.28,baseline=(current bounding box.center)]
    \drawexamplepile
    \draw[line width=1pt] \examplesector;
  \end{tikzpicture}
  \qquad
  \begin{tikzpicture}[pile view,scale=.56,baseline=(current bounding box.center)]
    \begin{scope}
      \clip \examplesector;
      \drawexamplepile
    \end{scope}
    \draw[line width=.8pt] \examplesector;
    % Move the labels of the bisected faces into the sector.
    \foreach \a/\b/\h in {5.5/3.5/0,5.5/4.5/0,4.5/3.5/1,
                             5.5/5.5/0,4.5/4.5/0,3.5/3.5/1} {
      \pgfmathtruncatemacro{\level}{\h+1}
      \pgfmathsetlengthmacro{\inset}{ifthenelse(\a==\b,3.3,0)*1pt}
      \node[font=\scriptsize,inner sep=0pt,xshift=\inset] at (\a,\b,\h) {$\level$};
    }
  \end{tikzpicture}
  \qquad\longmapsto\qquad
  \begin{array}{@{}ccccc@{}}
    && 1 \\
    & 1 && 2 \\
    1 && 1 && 2
  \end{array}
  \)
  \caption{A TSSCPP of order $3$.
    The one-twelfth sector is enlarged in the middle; this section determines TSSCPPs uniquely. The
    numbers give the heights of the horizontal faces with the floor at
    level~$1$. These heights give the corresponding
    $(0,3,3)$-Magog triangle.}
  \label{fig:tsscpp-example}
\end{figure}
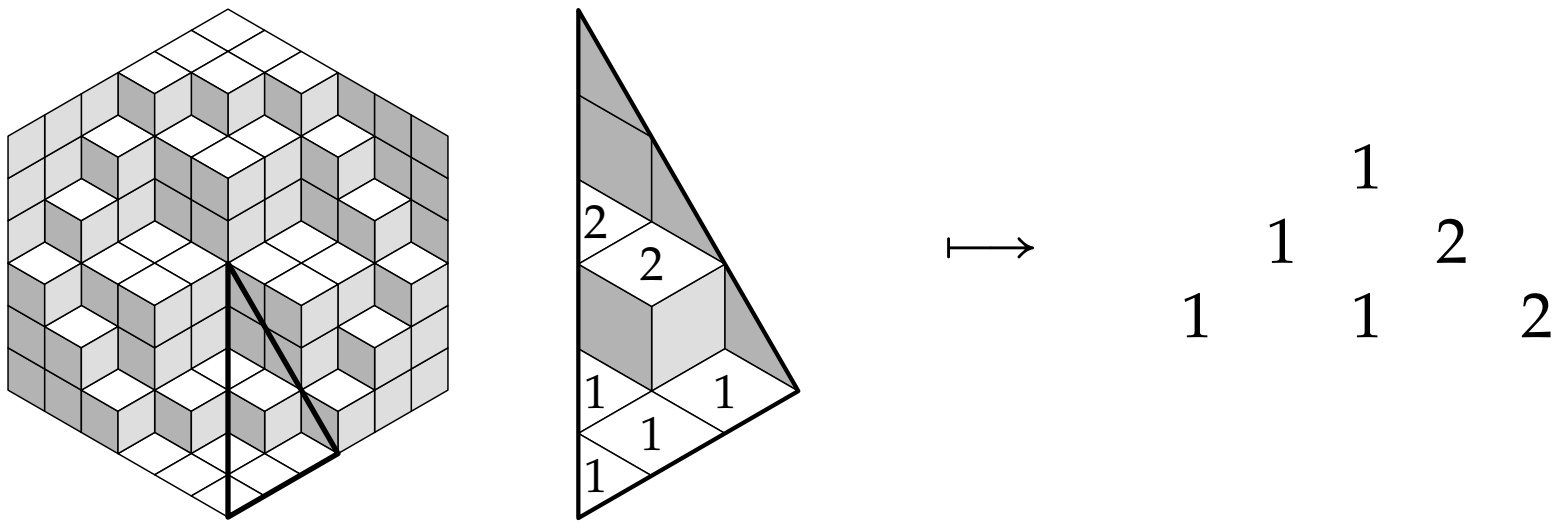

On the plane partition side, consider a \emph{totally symmetric
self-complementary plane partition} (TSSCPP) in a $2n\times2n\times2n$
box (see Figure~\ref{fig:tsscpp-example}). Mills, Robbins and
Rumsey~\cite{MRR86} introduced these objects,
which form Case~10 in Stanley's classification~\cite{Sta86}.
Andrews~\cite{And94} enumerated them in 1994, and
Zeilberger~\cite{Zei96} proved their equinumerosity with
$n\times n$ ASMs. The common number is
\begin{equation*}
\prod_{i=0}^{n-1}\frac{(3i+1)!}{(n+i)!}.
\end{equation*}
Soon afterwards, Kuperberg~\cite{Kup96} gave a completely different
proof of the ASM enumeration formula using the six-vertex model.

Regard a plane partition as a pile of unit cubes in one corner
of the box. Total symmetry means that permuting the three coordinates
preserves the pile. Self-complementarity means that reflection in
the centre of the box interchanges the pile and its complement.

An \emph{$(m,n,n)$-Magog triangle} is a triangular array of positive
integers $(a_{i,j})_{1\le j\le i\le n}$, arranged as for the monotone
triangles above. The entries increase also weakly along the northeast and
southeast diagonals, that is, $a_{i+1,j}\le a_{i,j}\le a_{i+1,j+1}$
for $1\le j\le i<n$. Instead of the strict increase along rows, they satisfy $a_{i,j}\le m+j$ for
$1\le j\le i\le n$. For $m=0$, these triangles are in bijection with
TSSCPPs in a $2n\times2n\times2n$ box, as illustrated in
Figure~\ref{fig:tsscpp-example}.

The conjecture that motivated our bounded identity concerns trapezoids
of width $k$, where $1\le k\le n$ and $k=n$ gives the triangles above.
For $m=0$, Mills, Robbins and Rumsey~\cite[Conjectures~7 and~$7'$]{MRR86}
conjectured in 1986 that the two families are equinumerous for each $k$.
They also gave two statistics on each family and conjectured that the
joint distributions agree. For full triangles the unrefined conjecture
asserts that there are as many ASMs of order $n$ as there are TSSCPPs in
a $2n\times2n\times2n$ box.
In 1996 Zeilberger~\cite{Zei96} proved the equality of the
two trapezoid counts for $m=0$ and every $k$. 

Krattenthaler~\cite{Kra96} introduced the parameter $m$ in 1996.
He conjectured equality of the joint distributions for $(m,n,k)$-Gog
and Magog trapezoids~\cite[Conjecture~5]{Kra16}.
The first author obtained constant term formulas for the refined
enumerations of both families, using truncated monotone triangles
on the Gog side and nonintersecting lattice paths on the Magog
side~\cite{FischerMagog}. Here we take $k=n$ and sum over both
statistics. The bounded Littlewood identity counts the Gog triangles
at $\mathbf x=\mathbf1$. Extracting coefficients at this specialization
gives exactly the entries of the lattice path Pfaffian for Magog
triangles in Theorem~\ref{magogtheorem}. This proves the 
triangle case for every $m$.

\begin{cor}\label{gogmagogequinumerosity}
For every nonnegative integer $m$ and every positive integer $n$,
the numbers of $(m,n,n)$-Gog triangles and $(m,n,n)$-Magog
triangles are equal.
\end{cor}

\subsection{Sketch of the proofs} We give a short outline of the proof.
\begin{itemize}
\item In Section~\ref{sec:bounded-identities}, we provide a first formula for
the bounded sum by involving reciprocal variables, a trick we learned from Macdonald's
proof of the bounded Hall--Littlewood identity~\cite[Chapter~III, \S5,
Example~5]{Mac95}. Symmetrization gives a sum over $S\subseteq[n]$ with a
product of two unbounded sums, one in the variables indexed by $S$ and
one in the reciprocals of those indexed by $[n]\setminus S$. By the
unbounded Littlewood identity in Theorem~\ref{unboundedlittlewoodtheorem},
each summand thus contains a product of two Pfaffians.

\item In Section~\ref{sec:elimination}, we want to use
Lemma~\ref{decompose} in reverse to turn the sum of products into a
single Pfaffian, up to a common factor. The lemma requires the two
Pfaffians for each partition to come from restrictions of two fixed
matrices. The trouble comes from the $\pi$-factors in
Theorem~\ref{unboundedlittlewoodtheorem}, which give rise to the product
\[
\prod_{1\le i<j\le n}\pi(z_i,z_j)
=\prod_{1\le i<j\le n}(z_i+z_j-z_i z_j).
\]
Here $z_i=x_i$ on one subset and $z_i=x_i^{-1}$ on the other, so the
product depends on which variables are inverted. This was the main
obstacle in the proof, and it was here that we needed AI assistance.
Even before turning to AI, we had a feeling that the paper by Ishikawa,
Okada, Tagawa and Zeng might be key~\cite[Theorem~1.1(b), (1.4)]{ishi2006}.
Only the AI was brave enough to try applying their wonderful Pfaffian
identity in all the ways one (or AI) could think of. This led to the remarkable
Lemma~\ref{fixedlistpfaffian}, which lets us absorb a factor depending on
the whole subset into the entries of the second Pfaffian. 

\item In Section~\ref{sec:magog-enumeration}, we take the familiar route
through non-intersecting lattice paths to count $(m,n,n)$-Magog triangles.
The Lindstr\"om--Gessel--Viennot determinant counts the path families for
each choice of endpoints. Stembridge's formula sums these determinants
to give a Pfaffian~\cite{Stembridge}.

\item In Section~\ref{sec:proofs}, we put the pieces together by
expressing the Pfaffian from Section~\ref{sec:elimination} in terms of
$\mathcal U$, giving Theorem~\ref{independentlittlewoodtheorem}. At
$\mathbf x=\mathbf1$, coefficient extraction gives the entries of the
Magog Pfaffian from Section~\ref{sec:magog-enumeration} and proves
Corollary~\ref{gogmagogequinumerosity}.

\item In Section~\ref{sec:unboundednumerator}, we return to the
unbounded identity. The determinant calculation behind
Lemma~\ref{fixedlistpfaffian} gives a formula for the numerator of
$\mathcal U$ in the variables $x_i(1-x_i)$. The reciprocal-pair identity
of Lemma~\ref{stablepfaffianquotient}, another key ingredient of the
proof, gives specializations of the numerator and explains why the
apparent poles at $x_i x_j=1$ in the bounded Pfaffian entries cancel.
\end{itemize}

\section{From unbounded to bounded identities}
\label{sec:bounded-identities}

The goal of this section is to prove Theorem~\ref{boundedgeneral} and its
consequence, Theorem~\ref{boundedlittlewood}. The former expresses bounded sums such as
$\Gamma_m(\mathbf x)$ as sums over subsets
$S\subseteq\{1,\ldots,n\}$ using the unbounded sum. 
In the latter, we specialize this identity to $\Gamma_m$ and put it in the Pfaffian form
needed in Section~\ref{sec:elimination}.

Such an expression also appears in the derivation of Macdonald's bounded Littlewood identity
for Hall--Littlewood polynomials~\cite[Chapter~III, \S5, Example~5]{Mac95}. In his proof, Macdonald considers the generating function
of bounded sums, that is,
\[
  \sum_{M=0}^{\infty} u^M
  \sum_{M\ge\lambda_1\ge\cdots\ge\lambda_n\ge0}
  P_\lambda(x_1,\ldots,x_n;t).
\]
He uses partial fraction decomposition to
derive a formula for this generating function. Taking the coefficient of
$u^M$ then gives his bounded Littlewood identity. 
Our result could be proved in a similar manner. However, we choose a somewhat different calculation, in which we keep the upper bound
$M$ fixed from the beginning and use a direct symmetrization argument.

To state Theorem~\ref{boundedgeneral}, we need some preparation.
Write $[n]=\{1,\ldots,n\}$. For $\mathbf x=(x_1,\ldots,x_n)$ and
$S\subseteq[n]$, let $\mathbf x_S=(x_i)_{i\in S}$ and
$\mathbf x_S^{-1}=(x_i^{-1})_{i\in S}$, in increasing order of the indices $i$.
For symmetrization, we write
\begin{equation*}
\sym_{\mathbf x}f(\mathbf x)
=\sum_{\sigma\in\mathfrak S_n}f(x_{\sigma(1)},\ldots,x_{\sigma(n)}).
\end{equation*}
Let $s(x,y)$ be a rational function satisfying
$s(x^{-1},y^{-1})=s(y,x)/(xy)$, as does $s(x,y)=xy+1-x$. Set
\begin{equation*}
\mathcal U_s(\mathbf x)=\sym_{\mathbf x}\left[
 \prod_{1\le i<j\le n}\frac{s(x_i,x_j)}{x_j-x_i}
 \sum_{0\le k_1<\cdots<k_n<\infty}\prod_{i=1}^n x_i^{k_i}\right].
\end{equation*}
For $s(x,y)=xy+1-x$ we recover $\mathcal U_s(\mathbf x)=\mathcal U(\mathbf x)$,
see \eqref{eqn:rob} and \eqref{eqn:UGamma}.

We next show that $\mathcal U_s(\mathbf x)$ is a rational function, so that we may evaluate it
at inverse variables as required in Theorem~\ref{boundedgeneral}.
For the sum of monomials in the definition of $\mathcal U_s(\mathbf x)$, we have
\begin{equation}\label{increasingmonomials}
\sum_{0\le k_1<\cdots<k_n<\infty}\prod_{i=1}^n x_i^{k_i}
=\frac{1}{1-x_1\cdots x_n}
 \prod_{i=2}^n\frac{x_i\cdots x_n}{1-x_i\cdots x_n}
=\prod_{i=1}^n\frac{x_i^{i-1}}{1-x_i\cdots x_n}.
\end{equation}
Indeed, write
\begin{equation*}
\prod_{i=1}^n x_i^{k_i}
=(x_1\cdots x_n)^{k_1}
 \prod_{i=2}^n(x_i\cdots x_n)^{k_i-k_{i-1}}.
\end{equation*}
Summing independently over $k_1=0,1,\ldots$ and $k_i-k_{i-1}=1,2,\ldots$ for
$2\le i\le n$ gives the first equality. The second follows from
$\prod_{i=2}^n(x_i\cdots x_n)=\prod_{i=1}^n x_i^{i-1}$.

By \eqref{increasingmonomials}, the expression being symmetrized in the
definition of $\mathcal U_s(\mathbf x)$ is rational, and hence so is its symmetrization.
We obtain $\mathcal U_s(x_1^{-1},\ldots,x_n^{-1})$ by replacing each $x_i$ by
$x_i^{-1}$ in this rational function.

\begin{theorem}\label{boundedgeneral}
Let $n\ge1$ and $M\ge0$ be integers. We have
\begin{equation*}
\sym_{\mathbf x}\left[
 \prod_{1\le i<j\le n}\frac{s(x_i,x_j)}{x_j-x_i}
 \sum_{0\le k_1<\cdots<k_n\le M}\prod_{i=1}^n x_i^{k_i}\right]
=\sum_{S\subseteq[n]}\left(\prod_{\substack{1\le j\le n\\j\in T}}x_j^M\right)
 \prod_{\substack{1\le i,j\le n\\i\in S,\,j\in T}}\frac{s(x_i,x_j)}{x_j-x_i}
 \mathcal U_s(\mathbf x_S)\mathcal U_s(\mathbf x_T^{-1}),
\end{equation*}
where $T=[n]\setminus S$.
\end{theorem}

\begin{proof}
We first write the bounded sum of monomials on the left side of the asserted identity as
\begin{equation}\label{boundedmonomials}
\sum_{0\le k_1<\cdots<k_n\le M}\prod_{i=1}^n x_i^{k_i}
=\sum_{l=0}^n(-1)^{n-l}
 \left(\sum_{0\le k_1<\cdots<k_l<\infty}\prod_{i=1}^l x_i^{k_i}\right)
 \left(\sum_{M<k_n\le\cdots\le k_{l+1}<\infty}\prod_{i=l+1}^n x_i^{k_i}\right),
\end{equation}
where the first sum in parentheses is $1$ for $l=0$ and the second is $1$ for $l=n$.
To verify the identity, fix a monomial $x_1^{k_1}\cdots x_n^{k_n}$ with
nonnegative exponents. If $k_n\le M$, only the term with $l=n$ can
contribute on the right. It contributes $1$ precisely when
$k_1<\cdots<k_n$.

Suppose now that $k_n>M$. In each term on the right, a strictly increasing
list of $k_i$'s followed by a weakly decreasing list of $k_i$'s. Thus a monomial can occur
only if its exponents have the form
\begin{equation*}
k_1<\cdots<k_j\ge k_{j+1}\ge\cdots\ge k_n,
\end{equation*}
where $j$ is the first index at which the maximum is attained.
Since $k_j\ge\cdots\ge k_n>M$, we may put $k_j$ either at the end of the
increasing part or at the beginning of the weakly decreasing part.
These are the only possible splits. They give $l=j$ and $l=j-1$,
respectively, so the coefficient of the monomial is
$(-1)^{n-j}+(-1)^{n-j+1}=0$. This proves the identity.

We now rewrite the second factor of the summand indexed by $l$ on the right of
\eqref{boundedmonomials}, that is the sum over $M<k_n\le\cdots\le k_{l+1}$,
in terms of strictly increasing exponents in the inverse variables taken in reverse order. This will give the
second unbounded factor $\mathcal U_s(\mathbf x_T^{-1})$ after symmetrization.

Indeed, for $0\le l<n$, we evaluate this sum by
summing $k_n-M-1$ and the differences $k_i-k_{i+1}$, $l+1\le i<n$,
independently over $0,1,\ldots$. Thus, for $0\le l\le n$,
\begin{equation}\label{decreasingmonomials}
(-1)^{n-l}\sum_{M<k_n\le\cdots\le k_{l+1}<\infty}\prod_{i=l+1}^n x_i^{k_i}
=\prod_{i=l+1}^n\frac{-x_i^{M+1}}{1-x_{l+1}\cdots x_i}
=\left(\prod_{i=l+1}^n x_i^M\right)
 \prod_{i=l+1}^n\frac{x_i^{i-n}}{1-x_{l+1}^{-1}\cdots x_i^{-1}}.
\end{equation}
To prove the second equality, put $t_i=x_{l+1}\cdots x_i$. Since
$1-t_i=-t_i(1-t_i^{-1})$, the two minus signs cancel and we obtain
\[
\frac{-x_i^{M+1}}{1-t_i}
=\frac{x_i^{M+1}t_i^{-1}}{1-t_i^{-1}}.
\]
Fix $i$ with $l+1\le i \le n$. In the product of the numerators,
$x_i^{-1}$ occurs once in each of $t_i^{-1},\ldots,t_n^{-1}$, hence
$n-i+1$ times. The resulting power of $x_i$ is therefore
$M+1-(n-i+1)=M+i-n$. Factoring out $x_i^M$ leaves $x_i^{i-n}$,
as in \eqref{decreasingmonomials}.

On the right-hand side of
\eqref{decreasingmonomials}, we keep the factor $\prod_{j=l+1}^n x_j^M$
and expand the remaining product by \eqref{increasingmonomials} in the
variables $x_n^{-1},\ldots,x_{l+1}^{-1}$, in this order. Thus in
\eqref{boundedmonomials} we replace the second factor together with
the sign $(-1)^{n-l}$ by
\begin{equation*}
\left(\prod_{j=l+1}^n x_j^M\right)
\sum_{0\le k_n<\cdots<k_{l+1}<\infty}\prod_{i=l+1}^n x_i^{-k_i}.
\end{equation*}
Multiplying by
$\prod_{1\le i<j\le n}\frac{s(x_i,x_j)}{x_j-x_i}$ and symmetrizing in
$x_1,\ldots,x_n$, we obtain
\begin{multline*}
\sym_{\mathbf x}\left[
 \prod_{1\le i<j\le n}\frac{s(x_i,x_j)}{x_j-x_i}
 \sum_{0\le k_1<\cdots<k_n\le M}\prod_{i=1}^n x_i^{k_i}\right]\\
=\sum_{l=0}^n\sym_{\mathbf x}\left[
 \prod_{1\le i<j\le n}\frac{s(x_i,x_j)}{x_j-x_i}
 \prod_{j=l+1}^n x_j^M
 \left(\sum_{0\le k_1<\cdots<k_l<\infty}\prod_{i=1}^l x_i^{k_i}\right)
 \left(\sum_{0\le k_n<\cdots<k_{l+1}<\infty}\prod_{i=l+1}^n x_i^{-k_i}\right)
 \right].
\end{multline*}
The relation imposed on $s$ is precisely what is needed for the inverse variables in reverse order, since
\begin{equation*}
\frac{s(x_j^{-1},x_i^{-1})}{x_i^{-1}-x_j^{-1}}
=\frac{s(x_i,x_j)}{x_j-x_i}.
\end{equation*}
Fix $S=\{\sigma(1),\ldots,\sigma(l)\}$ and $T=[n]\setminus S$.
The first monomial sum uses the variables $x_i$ for $i\in S$, and the
second uses $x_j^{-1}$ for $j\in T$. For $i\in S$ and $j\in T$, their
positions in $\sigma(1),\ldots,\sigma(n)$ satisfy
$\sigma^{-1}(i)\le l<\sigma^{-1}(j)$, so the pair contributes
$s(x_i,x_j)/(x_j-x_i)$.
Summing over the orders within $S$ gives $\mathcal U_s(\mathbf x_S)$.
For the second sum, read the indices in the order
$\sigma(n),\ldots,\sigma(l+1)$. Summing over these orders gives
$\mathcal U_s(\mathbf x_T^{-1})$. Finally sum over $S\subseteq[n]$.
\end{proof}

We now specialize Theorem~\ref{boundedgeneral} to $s(x,y)=xy+1-x$, so that $\mathcal U_s(\mathbf x)=\mathcal U(\mathbf x)$. To rewrite the two unbounded sums on complementary subsets in the form needed in Section~\ref{sec:elimination}, we summarize the following elementary facts, which will be also used throughout the paper.
Let $A=(a_{ij})_{1\le i<j\le 2n}$ be an upper triangular array.
\begin{itemize}
\item Its Pfaffian is given by
\begin{equation}\label{pf-matching}
\pf A=\sum_{M\text{ perfect matching of }[2n]}
 \sgn(\sigma_M)\prod_{k=1}^n a_{i_kj_k},
\end{equation}
where the pairs of $M$ are written with $i_k<j_k$ and
$i_1<\cdots<i_n$, and $\sigma_M$ has one-line notation
$i_1,j_1,\ldots,i_n,j_n$. 
\item Extend $A$ to a skew-symmetric matrix by setting $a_{ii}=0$ and
$a_{ji}=-a_{ij}$ for $i<j$. By Cayley's identity~\cite{Cayley1849},
\begin{equation*}
(\pf A)^2=\det[a_{ij}]_{1\le i,j\le 2n}.
\end{equation*}
\item For any $2n\times 2n$ matrix $T$, we have
\begin{equation*}
\pf(TAT^{\mathsf t})=\det(T)\pf A.
\end{equation*}
Indeed, one can see that the matching
sum on the left is multilinear and alternating in the rows of $T$, and at the
identity matrix it equals $\pf A$.
\item Grouping the matchings in \eqref{pf-matching} by the pair containing
$k$ gives the following expansion 
\begin{equation}\label{pf-row-expansion}
\pf A=\sum_{i=1}^{k-1}(-1)^{i+k+1}a_{ik}\,\pf A^{\widehat i,\widehat k}
 +\sum_{j=k+1}^{2n}(-1)^{k+j+1}a_{kj}\,\pf A^{\widehat k,\widehat j},
\end{equation}
where the hats indicate the rows and columns to be omitted.
\end{itemize}

By Theorem~\ref{unboundedlittlewoodtheorem}, it is convenient to write
\begin{equation}\label{unboundedpfaffian}
\mathcal V(\mathbf x)=\pf_{1-\chi_{\mathrm{odd}}(n)\le i<j\le n}
 \left[\begin{cases}1,&i=0,\\ \rho(x_i,x_j),&i\ge1\end{cases}\right],
\qquad
\mathcal U(\mathbf x)=\prod_{i=1}^n\frac1{1-x_i}
 \prod_{1\le i<j\le n}\frac{\pi(x_i,x_j)}{x_j-x_i}\,\mathcal V(\mathbf x),
\end{equation}
where the second equality is Theorem~\ref{unboundedlittlewoodtheorem}.

The first identity below follows from Theorem~\ref{boundedgeneral} by taking $s(x,y)=xy+1-x$ and $M=m+n-1$.
For Section~\ref{sec:elimination} we need the second form~\eqref{boundedextendedsubset}. In this version,
the two Pfaffians are indexed by complementary subsets $I,J$ of $[n+1]$
and the set $J$ of indices of the inverse variables has even size.

\begin{theorem}\label{boundedlittlewood}
Let $m\ge0$ and $n\ge1$ be integers. For $\mathbf x=(x_1,\ldots,x_n)$
and $T=[n]\setminus S$, we have
\begin{equation*}
\Gamma_m(\mathbf x)=\sum_{S\subseteq[n]}\left(\prod_{\substack{1\le j\le n\\j\in T}}x_j^{m+n-1}\right)
 \prod_{\substack{1\le i,j\le n\\i\in S,\,j\in T}}\frac{x_ix_j+1-x_i}{x_j-x_i}
 \mathcal U(\mathbf x_S)\mathcal U(\mathbf x_T^{-1}).
\end{equation*}
For the second identity, set $x_{n+1}=1$ and write $\mathbf x=(x_1,\ldots,x_{n+1})$.
For $I\subseteq[n+1]$, let $J=[n+1]\setminus I$ and set
$z_i=x_i$ for $i\in I$ and $z_i=x_i^{-1}$ for $i\in J$. Then
\begin{equation}\label{boundedextendedsubset}
\Gamma_m(\mathbf x_{[n]})=\prod_{i=1}^n\frac1{1-x_i}
 \sum_{\substack{I\subseteq[n+1]\\|J|\text{ even}}}(-1)^{\sum_{j\in J}j}
 \left(\prod_{\substack{1\le j\le n+1\\j\in J}}x_j^{m+2n-1}\right)
 \prod_{1\le i<j\le n}\frac{\pi(z_i,z_j)}{x_j-x_i}\,
 \mathcal V(\mathbf x_I)\mathcal V(\mathbf x_J^{-1}).
\end{equation}
\end{theorem}

\begin{proof}
Taking $s(x,y)=xy+1-x$ and $M=m+n-1$ in Theorem~\ref{boundedgeneral} gives the first identity.

\medskip

To obtain \eqref{boundedextendedsubset}, we apply the Pfaffian formula
\eqref{unboundedpfaffian} to $\mathcal U(\mathbf x_S)$ and $\mathcal U(\mathbf x_T^{-1})$.
With $z_i=x_i$ for $i\in S$ and $z_i=x_i^{-1}$ for $i\in T$, collecting
the factors for all pairs $1\le i<j\le n$ gives
\begin{equation*}
\Gamma_m(\mathbf x)=\prod_{i=1}^n\frac{1}{1-x_i}
\sum_{S\subseteq[n]}(-1)^{\sum_{i\in T}(n+1-i)}
\left(\prod_{\substack{1\le j\le n\\j\in T}}x_j^{m+2n-1}\right)
\prod_{1\le i<j\le n}\frac{\pi(z_i,z_j)}{x_j-x_i}\,
\mathcal V(\mathbf x_S)\mathcal V(\mathbf x_T^{-1}).
\end{equation*}
To see this, for $j\in T$ we use
\begin{equation}
\label{eqn:middle}
\frac{1}{1-x_j^{-1}}=\frac{-x_j}{1-x_j},\qquad
\frac{1}{x_j^{-1}-x_i^{-1}}=\frac{-x_ix_j}{x_j-x_i}\quad(i\in T,\ i<j),\quad
x_ix_j+1-x_i=x_j\pi(x_i,x_j^{-1})\ (i\in S).
\end{equation}
Hence the factor $x_j^{m+n-1}$ is multiplied by $x_j$ from $1/(1-x_j^{-1})$ and by one further $x_j$ from each of the $n-1$ pairs containing $j$. Thus it becomes $x_j^{m+2n-1}$, and the numerator belonging to every pair $i<j$ is $\pi(z_i,z_j)$.

To obtain the sign $(-1)^{\sum_{i\in T}(n+1-i)}$ in the sum over $S$,
write all differences as $x_j-x_i$ for $i<j$. A pair $i<j$ contributes
a minus sign exactly when $i\in T$. For two indices in $T$ this follows
from the second equality in \eqref{eqn:middle} above. For a mixed pair the variable indexed
by $T$ comes first in the difference.
For each $i\in T$ there are $n-i$ choices of $j>i$. Including the minus sign
from $1/(1-x_i^{-1})$, we obtain
\begin{equation*}
\prod_{i\in T}(-1)^{1+(n-i)}=(-1)^{\sum_{i\in T}(n+1-i)}.
\end{equation*}

It remains to extend $S,T$ to a partition $I,J$ of $[n+1]$ with $|J|$ even.
If $|T|$ is odd, we take $I=S$ and $J=T\cup\{n+1\}$, adding the argument
$x_{n+1}^{-1}=1$ to $\mathcal V(\mathbf x_T^{-1})$. If $|T|$ is even, we take
$I=S\cup\{n+1\}$ and $J=T$, adding $x_{n+1}=1$ to $\mathcal V(\mathbf x_S)$.

In either case the product of Pfaffians is preserved because
\begin{equation*}
\mathcal V(x_1,\ldots,x_r,1)=\mathcal V(x_1,\ldots,x_r)\qquad(r\ge0).
\end{equation*}
To see this, we distinguish between odd and even $r$.
In both cases, we start with the matrix defining $\mathcal V(x_1,\ldots,x_r,1)$
on the left. Since $\rho(x,1)=1$, its last column has entries $1$ above the diagonal.

For odd $r$, move the last row and column together to the front, then negate
both. The two signs coming from moving and negating cancel, and the resulting matrix is the one defining
$\mathcal V(x_1,\ldots,x_r)$, with entries $1$ above the diagonal in its first row.

For even $r$, add the first row to the last and
do the same for the columns. The last column has just one nonzero
entry, the $1$ in the first row, and expansion using \eqref{pf-row-expansion} along this column has
sign $+1$ and leaves the Pfaffian $\mathcal V(x_1,\ldots,x_r)$.

Every even $J\subseteq[n+1]$ occurs
once, since $T=J\cap[n]$. Moreover,
\begin{equation*}
\sum_{j\in T}(n+1-j)=(n+1)|T|-\sum_{j\in T}j
\equiv\sum_{j\in J}j\pmod 2.
\end{equation*}
Since $x_{n+1}^{m+2n-1}=1$, this proves \eqref{boundedextendedsubset}.
\end{proof}

\section{Elimination of the prefactors}
\label{sec:elimination}
\setlength{\emergencystretch}{2em}

The goal of this section is to write \eqref{boundedextendedsubset} up to a factor as one Pfaffian.
This is essentially accomplished in Theorem~\ref{gogcoefficienttheorem}, in a more general setting.

We first outline the argument and give the details later in this section.
We aim to use Lemma~\ref{decompose}.
In order to be able to do this, each summand 
of \eqref{boundedextendedsubset} must be --- 
up to a common factor and the sign --- transformed into the product of
the Pfaffians of two fixed matrices associated with $I$ and $J$, respectively.
The powers $x_j^{m+2n-1}$ can be included into the matrix associated with $J$ by multiplying rows and columns.
However, the obstacle to applying the lemma directly to \eqref{boundedextendedsubset}
is the product $\prod_{1\le i<j\le n}\pi(z_i,z_j)$, since the choice
of $I,J$ determines which variables $x_i$ are inverted.

We will start with the following change of variables
\begin{equation}
\label{eq:varchange}
x_i=\frac{1-y_i}{1+y_i},\qquad\text{so that}\qquad
x_i^{-1}=\frac{1+y_i}{1-y_i},\qquad
\pi(x_i,x_j)\rho(x_i,x_j)=\frac{x_j-x_i}{1-x_ix_j}=\frac{y_i-y_j}{y_i+y_j},
\end{equation}
see \eqref{rdefinition} for the definition of $\pi$ and $\rho$.
This is convenient because key to our proof is an identity from \cite[Theorem~1.1(b), (1.4)]{ishi2006}, 
which is directly applicable after this transformation.
Note that the effect of this change of variables is that 
$x_i\mapsto x_i^{-1}$ becomes
$y_j\mapsto-y_j$, which is obvious from \eqref{eq:varchange}. Also $x_{n+1}=1$ gives $y_{n+1}=0$.

For  $i,j\in I$, we multiply and divide each factor
$\pi(x_i,x_j)$ in \eqref{boundedextendedsubset} by $\rho(x_i,x_j)$. We may include $j=n+1$ if $n+1\in I$,
since $\pi(x_i,1)=\rho(x_i,1)=1$. Under the change of variables above,
each factor $\rho(x_i,x_j)\pi(x_i,x_j)$ becomes $(y_i-y_j)/(y_i+y_j)$, see \eqref{eq:varchange}.
Schur's Pfaffian identity \eqref{schurPfaffianBothParities} expresses $\prod_{\substack{1\le i<j\le n+1\\i,j\in I}}\frac{y_i-y_j}{y_i+y_j}$ as a Pfaffian. Altogether we obtain 
\begin{equation}
\label{eqn:I}
\prod_{\substack{1 \le i < j \le n\\i,j \in I}} \pi(x_i,x_j) = 
\frac{1}{\prod\limits_{\substack{1 \le i < j \le n+1\\i,j \in I}} \rho(x_i,x_j)}
\pf_{\substack{1-\chi_{\mathrm{odd}}(n+1)\le i<j\le n+1 \\ i,j \in I\cup\{0\}}}
\left[\begin{cases}
1,&i=0,\\[2pt]
\displaystyle\frac{y_i-y_j}{y_i+y_j},&i\ge1
\end{cases}\right].
\end{equation} 

After we multiply the rows and columns of the Schur Pfaffian
to include certain one-variable factors, this will be the Pfaffian for the set
$I$ in the summand of Lemma~\ref{decompose} indexed by $I$. This
may be surprising at first since, at the moment, there is still a Pfaffian associated
with $I$ left. However, this Pfaffian will essentially be absorbed by the Pfaffian associated with $J$ 
in the course of modifying the latter.

Indeed, to form the modified Pfaffian
associated with $J$, we combine $\mathcal V(\mathbf x_J^{-1})$ with the remaining
factors. Consider first the quotient left from $\mathcal V(\mathbf x_I)$
and in the denominator $\prod_{\substack{1\le i<j\le n+1\\i,j\in I}}\rho(x_i,x_j)$ from \eqref{eqn:I}. We will 
write this quotient as
\begin{equation}
\label{eqn:VQ}
\frac{\mathcal V(\mathbf x_I)}{\displaystyle\prod_{\substack{1\le i<j\le n+1\\i,j\in I}}\rho(x_i,x_j)}
=\frac{Q(\mathbf y_I)}{\displaystyle\prod_{\substack{1\le i<j\le n+1\\i,j\in I}}Q(y_i,y_j)},
\end{equation}
where $Q$ is defined in \eqref{pfaffianquotient} and the equality follows
from \eqref{twovariableq}. The symmetric power series 
$Q$ will turn out to be crucial to our
proof because it has several nice properties; in particular it is a stable symmetric formal power series. 

For $J=\varnothing$ we have $I=[n+1]$, so the quotient in \eqref{eqn:VQ} becomes
$Q(\mathbf y)/\prod_{1\le i<j\le n+1}Q(y_i,y_j)$, where
$\mathbf y=(y_1,\ldots,y_{n+1})$. This is precisely the common factor pulled outside
of the Pfaffian before we apply Lemma~\ref{decompose}. 

To outline the calculation of this section further, we first take out the
numerator $Q(\mathbf y)$ of this common factor. We will eventually include the ratio
$Q(\mathbf y_I)/Q(\mathbf y)$ in the Pfaffian on $J$.
Now, if we were to pass from $\mathbf y_I$ to $\mathbf y$ in $Q(\mathbf y_I)$,
the variables $\mathbf y_J$ would have to be added to $\mathbf y_I$. What we can do at the cost of multiplying with $Q(y_j,-y_j)^{-1}$ is adjoin both $y_j$ and $-y_j$ for all $j \in J$, see \eqref{oppositepair}. This gives
\begin{equation}\label{complementaryQratio}
\frac{Q(\mathbf y_I)}{Q(\mathbf y)}
=\frac{Q(-\mathbf y_J,\mathbf y)}{Q(\mathbf y)}
 \prod_{\substack{1\le j\le n+1\\j\in J}}\frac{1}{Q(y_j,-y_j)}.
\end{equation}
We now use the second Pfaffian in \eqref{boundedextendedsubset}, namely
$\mathcal V(\mathbf x_J^{-1})$. The miracle here is that multiplying each entry
$\rho(x_i^{-1},x_j^{-1})$ of $\mathcal V(\mathbf x_J^{-1})$ by $Q(-y_i,-y_j,\mathbf y)/Q(\mathbf y)$
multiplies this Pfaffian by $Q(-\mathbf y_J,\mathbf y)/Q(\mathbf y)$,
the first factor on the right of \eqref{complementaryQratio}.
This is \eqref{pfaffianOnNegativeSubset} below, with
$K(-y_i,-y_j)=\rho(x_i^{-1},x_j^{-1})$. In Lemma~\ref{fixedlistpfaffian}
we derive this miracle from a Pfaffian identity of Ishikawa, Okada, Tagawa and
Zeng~\cite[Theorem~1.1(b), (1.4)]{ishi2006}, recalled in \eqref{iotzPfaffianFixedRows}.

To obtain the second factor, namely 
$\prod_{\substack{1\le j\le n+1\\j\in J}}\frac{1}{Q(y_j,-y_j)}$,
in \eqref{complementaryQratio}, we divide
row and column $j$ of the Pfaffian associated with $J$ by $Q(y_j,-y_j)$ for each $j\in J$. This cancels
the second product on the right of \eqref{complementaryQratio}.
The resulting Pfaffian associated with $J$ equals the factor
$\mathcal V(\mathbf x_J^{-1})Q(\mathbf y_I)/Q(\mathbf y)$ in the
summand indexed by $I,J$.

The remaining factors are a product over $j\in J$ and can therefore be
absorbed into the Pfaffian associated with $J$ by multiplying row and column $j$.

\subsection{Settings}

The main result of this section, Theorem~\ref{gogcoefficienttheorem}, holds in a more general setting than the one used above. We now describe that setting.

Let $P(s,t)$ be a symmetric formal power series with $P(s,0)=1$,
and let $\alpha(t)$ be any formal power series with $\alpha(0)=1$ and
$\alpha(t)\alpha(-t)=1$. For this choice of $P$ we set
\begin{equation*}
K(s,t)=\frac{s-t}{(s+t)P(s,t)}.
\end{equation*}
We assume in addition that there exist formal power series $u(s)$ and
$v(s)$, with $u$ odd, nonzero coefficient of $s$ in $u(s)$ and $v(0)=1$,
for which $P$ and $K$ satisfy
\begin{equation}\label{kernelcompatibility}
\frac{u(s)-u(t)}{u(s)+u(t)}
=\frac{s-t}{s+t}\frac{P(s,-t)P(-s,t)}{P(s,t)P(-s,-t)}
\end{equation}
and
\begin{equation}\label{pfaffiancompatibility}
K(-s,-t)=\frac{u(s)v(t)-v(s)u(t)}{u(s)+u(t)}.
\end{equation}

A family $(f_n)_{n\ge1}$ of symmetric polynomials or symmetric formal power series,
with $f_n$ in $n$ variables, is \emph{stable} if
\begin{equation*}
f_{n+1}(x_1,\ldots,x_n,0)=f_n(x_1,\ldots,x_n)\qquad(n\ge1).
\end{equation*}

We now introduce the stable symmetric formal power series $Q (\mathbf y)$ that will play an important role later in the section. First, for $\mathbf y=(y_1,\ldots,y_n)$ with $n$ even, we write
$\mathcal K(\mathbf y)=\pf_{1\le i<j\le n}\bigl[K(y_i,y_j)\bigr]$.
For odd $n$, we set
\begin{equation*}
\mathcal K(\mathbf y)=\pf_{0\le i<j\le n}
\left[\begin{cases}
1,&i=0,\\
K(y_i,y_j),&1\le i<j\le n
\end{cases}\right].
\end{equation*}
For any $n\ge0$ and $\mathbf y=(y_1,\ldots,y_n)$, we then define
\begin{equation}\label{pfaffianquotient}
Q(\mathbf y)=\frac{\mathcal K(\mathbf y)}
{\displaystyle\prod_{1\le i<j\le n}
\frac{u(y_i)-u(y_j)}{u(y_i)+u(y_j)}}.
\end{equation}
For two variables, \eqref{kernelcompatibility} gives
\begin{equation}\label{twovariableq}
Q(s,t)=K(s,t)\frac{u(s)+u(t)}{u(s)-u(t)}
=\frac{P(-s,-t)}{P(s,-t)P(-s,t)}.
\end{equation}
Hence, for every $n\ge0$,
\begin{equation}\label{normalizedpfaffianquotient}
\frac{Q(\mathbf y)}{\prod_{1\le i<j\le n}Q(y_i,y_j)}=
\frac{\mathcal K(\mathbf y)}{\prod_{1\le i<j\le n}K(y_i,y_j)}.
\end{equation}

For $\mathbf y=(y_1,\ldots,y_{n+1})$, $n\ge0$, we finally set
\begin{equation}\label{originalsubsetseries}
\Phi(\mathbf y)=
\sum_{\substack{I\subseteq[n+1]\\|J|\text{ even}}}
(-1)^{\sum_{j\in J}j}\left(\prod_{\substack{1\le i\le n+1\\i\in I}}\alpha(y_i)\right)
\mathcal K(\mathbf y_I)\,\mathcal K(-\mathbf y_J)
\prod_{1\le i<j\le n+1}P(z_i,z_j),
\end{equation}
where $J=[n+1]\setminus I$, $z_i=y_i$ for $i\in I$ and
$z_i=-y_i$ for $i\in J$. In Theorem~\ref{gogcoefficienttheorem}, we will compute this sum.

In order to prove Theorem~\ref{independentlittlewoodtheorem}, we eventually need the following specializations for $m \ge 0$ and $n \ge 1$:
\begin{equation}\label{gogspecialization}
P(s,t)=\frac{1+s+t-3st}{(1+s)(1+t)},\quad
\alpha(t)=\left(\frac{1+t}{1-t}\right)^{m+2n-1},\quad u(t)=\frac{t(1-t^2)}{1-9t^2},\quad v(t)=\frac{1-t}{1+3t}.
\end{equation}
Then, under the change of variables \eqref{eq:varchange}, $P(y_i,y_j)=\pi(x_i,x_j)$, $K(y_i,y_j)=\rho(x_i,x_j)$, and
\begin{equation*}
\prod_{\substack{1\le j\le n+1\\j\in J}}x_j^{m+2n-1}
=\frac{\displaystyle\prod_{\substack{1\le i\le n+1\\i\in I}}\alpha(y_i)}
 {\displaystyle\prod_{i=1}^{n+1}\alpha(y_i)}.
\end{equation*}
Consequently, we have
\begin{equation}\label{boundedfromphi}
\Gamma_m(x_1,\ldots,x_n)
=\left.\frac{\Phi(\mathbf y)}
 {\displaystyle\prod_{i=1}^{n+1}\alpha(y_i)
 \prod_{1\le i<j\le n+1}(x_j-x_i)}\right|_{y_{n+1}=0}
\end{equation}
as $P(z_j,z_{n+1})=1$ at $y_{n+1}=0$ and
$\prod_{j=1}^n(x_{n+1}-x_j)=\prod_{j=1}^n(1-x_j)$ at $x_{n+1}=1$.

\subsection{A Pfaffian expansion over complementary subsets}
\label{sec:complementary-subsets}

After rewriting \eqref{originalsubsetseries} as indicated in the sketch at the beginning of the section,
we shall use the following expansion in reverse, to combine the Pfaffians on complementary subsets.

\begin{lemma}\label{decompose}
For skew-symmetric matrices $(a_{ij})_{1\le i,j\le n}$ and
$(b_{ij})_{1\le i,j\le n}$ of even order $n$, we have
\begin{equation*}
\pf_{1\le i<j\le n}[a_{ij}+b_{ij}]
=\sum_{\substack{S\subseteq\{1,\ldots,n\}\\ |S|\ {\rm even}}}
 (-1)^{\sum_{i\in S}i-\binom{|S|+1}{2}}
\pf_{\substack{1\le i<j\le n\\i,j\in S}}[a_{ij}]
 \pf_{\substack{1\le i<j\le n\\i,j\notin S}}[b_{ij}].
\end{equation*}
\end{lemma}

\begin{proof}
Expand the left side of the statement as a sum over perfect matchings.
For every pair, choose $a_{ij}$ or $b_{ij}$. Let $S=\{i_1<\cdots<i_{2k}\}$ consist of the indices
paired by the chosen $a_{ij}$. Moving them to the front preserves the
order within $S$ and its complement and requires
$\sum_{j=1}^{2k}(i_j-j)=\sum_{i\in S}i-\binom{|S|+1}{2}$ transpositions
of adjacent indices. After accounting for this sign, summing independently over the perfect
matchings of $S$ and its complement gives the product of the two Pfaffians.
\end{proof}

We give more detail how Lemma~\ref{decompose} will be used to combine the
summands in \eqref{originalsubsetseries}, paying particular attention on how the necessary rewriting 
of \eqref{originalsubsetseries} can be discovered.  Apart from the sign
$(-1)^{\sum_{j\in J}j}$, the part of a summand that has to be reorganized is
\begin{equation}\label{summandBeforeSchur}
\mathcal K(\mathbf y_I)\,\mathcal K(-\mathbf y_J)
\prod_{\substack{1\le i\le n+1\\i\in I}}\alpha(y_i)
\prod_{\substack{1\le i<j\le n+1\\i,j\in I}}P(y_i,y_j)
\prod_{\substack{1\le i,j\le n+1\\i\in I,\,j\in J}}P(y_i,-y_j)
\prod_{\substack{1\le i<j\le n+1\\i,j\in J}}P(-y_i,-y_j).
\end{equation}
For $i,j\in I$ we have
\begin{equation*}
P(y_i,y_j)=\frac{y_i-y_j}{y_i+y_j}\frac1{K(y_i,y_j)}.
\end{equation*}
Schur's Pfaffian identity \cite[(1.2)]{ishi2006} gives, for either parity
of $r$,
\begin{equation}\label{schurPfaffianBothParities}
\prod_{1\le i<j\le r}\frac{y_i-y_j}{y_i+y_j}
=\pf_{1-\chi_{\mathrm{odd}}(r)\le i<j\le r}
\left[\begin{cases}
1,&i=0,\\[2pt]
\displaystyle\frac{y_i-y_j}{y_i+y_j},&i\ge1
\end{cases}\right].
\end{equation}
Apply \eqref{schurPfaffianBothParities} to 
$\prod_{\substack{1\le i<j\le n+1\\i,j\in I}}P(y_i,y_j) K(y_i,y_j)$
and multiply row
and column $i$ by $\alpha(y_i)$ for each $i\in I$. For odd $|I|$, the
$(0,j)$-entry then becomes $\alpha(y_j)$. Taking this Pfaffian out of
\eqref{summandBeforeSchur} leaves
\begin{equation*}
\frac{\mathcal K(\mathbf y_I)}
 {\displaystyle\prod_{\substack{1\le i<j\le n+1\\i,j\in I}}K(y_i,y_j)}
\;\mathcal K(-\mathbf y_J)
\prod_{\substack{1\le i<j\le n+1\\i,j\in J}}P(-y_i,-y_j)
\prod_{\substack{1\le i,j\le n+1\\i\in I,\,j\in J}}P(y_i,-y_j).
\end{equation*}
For $J=\varnothing$, the current Pfaffian associated with $J$, $\mathcal K(-\mathbf y_J)$, is equal to $1$, so the common factor
we take out before applying  Lemma~\ref{decompose} must be
\begin{equation*}
\frac{\mathcal K(\mathbf y)}{\displaystyle\prod_{1\le k<l\le n+1}K(y_k,y_l)}.
\end{equation*}
The important observation is now the following: If one matrix works indeed for every even $J$, then the case $J=\{i,j\}$, with $i<j$,
determines its $(i,j)$-entry: it is the quotient by the common factor above.
Using $K(-y_i,-y_j)P(-y_i,-y_j)=(y_i-y_j)/(y_i+y_j)$,
we obtain
\begin{equation}\label{twoIndexPfaffianEntry}
\frac{y_i-y_j}{y_i+y_j}\,
\frac{\mathcal K(\mathbf y_{[n+1]\setminus\{i,j\}})}{\mathcal K(\mathbf y)}
\prod_{\substack{1\le k<l\le n+1\\ k\in\{i,j\}\text{ or }l\in\{i,j\}}}K(y_k,y_l)
\prod_{\substack{1\le k\le n+1\\k\notin\{i,j\}}}P(y_k,-y_i)P(y_k,-y_j).
\end{equation}
In the remainder of this section, we will show that
these entries indeed work for
every even $J$.

\subsection{Two properties of $Q(\mathbf y)$}

We now establish the two lemmas that allow us to incorporate
$Q(\mathbf y_I)/Q(\mathbf y)$ into the Pfaffian on $J$.
Lemma~\ref{stablepfaffianquotient} shows that $Q$ is a symmetric formal power series and establishes the effect of adding $t,-t$ to the set of variables; this implies in particular that $Q$ is stable. %Adjoining $(y_j,-y_j)$ to $\mathbf y_I$
%for each $j\in J$ then gives \eqref{complementaryQratio}.
Lemma~\ref{fixedlistpfaffian} shows how to incorporate a factor depending on all
the variables into the Pfaffian on $J$ by multiplying its entries.

\begin{lemma}\label{stablepfaffianquotient}
For $n \ge 0$, let $\mathbf y=(y_1,\ldots,y_n)$. Then $Q(\mathbf y)$ is a symmetric formal power series and satisfies
\begin{equation}\label{oppositepair}
Q(\mathbf y,t,-t)=\frac{P(t,-t)}{P(t,t)P(-t,-t)}Q(\mathbf y).
\end{equation}
In particular, the series $Q(\mathbf y)$ form a stable family with
constant term $1$.
\end{lemma}

\begin{proof}
First suppose that $n=2k$. We show that $Q(\mathbf y)$ is a symmetric power series. Multiply the numerator and
denominator in the definition of $Q(\mathbf y)$ by $\prod_{1\le i<j\le2k}(y_i+y_j)$.
In each term of the matching expansion of $\mathcal K(\mathbf y)$, this product clears
the factors $y_i+y_j$ from the denominators of the Pfaffian entries.
Since the product is symmetric and $\mathcal K(\mathbf y)$ is antisymmetric,
the result is an antisymmetric formal power series. By \eqref{kernelcompatibility}
the new denominator is
\begin{equation*}
\prod_{1\le i<j\le2k}(y_i-y_j)\prod_{1\le i<j\le2k}
\frac{P(y_i,-y_j)P(-y_i,y_j)}{P(y_i,y_j)P(-y_i,-y_j)}.
\end{equation*}
Since the numerator is antisymmetric, the 
 first product $\prod_{1\le i<j\le2k}(y_i-y_j)$ divides the numerator and the quotient is symmetric.
 As $P(x,y)$ is symmetric and $P(x,0)=1$, the second product is a symmetric power series with constant term $1$, hence invertible. We conclude that $Q(\mathbf y)$ is a symmetric power series.

To prove \eqref{oppositepair}, we first write $Q(\mathbf y,t,s)$ using its definition
\eqref{pfaffianquotient}, keeping $s$ independent of $t$ until we have cancelled the factor $t+s$.
We will see that when we set $s=-t$, only the matchings that pair $t$ with $s$ survive.

The pair $(t,s)$ contributes
$(u(t)-u(s))/(u(t)+u(s))$ to the product in the denominator. Thus each
term in the matching expansion of the Pfaffian is
multiplied by the reciprocal $(u(t)+u(s))/(u(t)-u(s))$.
At $s=-t$ its numerator is zero, since $u$ is odd, and its denominator
is $2u(t)\neq0$. If a matching pairs $t$ with $y_i$ and $s$ with $y_j$,
the sums in the denominators of $K(y_i,t)$ and $K(y_j,s)$ become
$y_i+t$ and $y_j-t$ at $s=-t$. Both are nonzero, and the
$P$-factors have constant term $1$. Thus this term vanishes.

If the matching pairs $t$ with $s$, the denominator of $K(t,s)$ contains
$t+s$, which divides $u(t)+u(s)$ because $u$ is odd. We can therefore
cancel before setting $s=-t$. By \eqref{twovariableq}, the factor for this pair is
\begin{equation*}
\frac{u(t)+u(s)}{u(t)-u(s)}K(t,s)
=\frac{P(-t,-s)}{P(t,-s)P(-t,s)}
\quad\xrightarrow{s=-t}\quad
\frac{P(t,-t)}{P(t,t)P(-t,-t)}.
\end{equation*}
Adjoining the last pair $(t,s)$ to a matching of $\mathbf y$ preserves
its sign. For $1\le i\le2k$, the factors for $(y_i,t)$ and $(y_i,s)$
in the denominator of \eqref{pfaffianquotient} satisfy
\begin{equation*}
\left.
\frac{u(y_i)-u(t)}{u(y_i)+u(t)}\cdot
\frac{u(y_i)-u(s)}{u(y_i)+u(s)}
\right|_{s=-t}
=\frac{u(y_i)-u(t)}{u(y_i)+u(t)}\cdot
\frac{u(y_i)+u(t)}{u(y_i)-u(t)}
=1,
\end{equation*}
since $u(-t)=-u(t)$. The remaining quotient is therefore
$Q(\mathbf y)$, proving \eqref{oppositepair} for even $n$.

We consider the case $n$ is odd. We first show that $Q(0,\mathbf y)=Q(\mathbf y)$.
Since $K(0,y_i)=-1$, the matrix defining $\mathcal K(0,\mathbf y)$ is obtained from the one
defining $\mathcal K(\mathbf y)$ by negating its first row and column.
Hence $\mathcal K(0,\mathbf y)=-\mathcal K(\mathbf y)$.
In the denominator of \eqref{pfaffianquotient}, each new pair contributes
$(u(0)-u(y_i))/(u(0)+u(y_i))=-1$. The product of these $n$ factors is $(-1)^n=-1$,
so the two signs cancel and $Q(0,\mathbf y)=Q(\mathbf y)$.
Thus $Q(\mathbf y)$ is a symmetric formal power series by the even case.
Hence also $Q(\mathbf y,t,-t)=Q(0,\mathbf y,t,-t)$.
We may now apply the even case of \eqref{oppositepair} to $(0,\mathbf y)$.
This proves \eqref{oppositepair} for odd $n$.

To prove stability, first consider the case $n$ is odd. Then 
$Q(\mathbf y,0) = Q(0,\mathbf y)=Q(\mathbf y)$ by symmetry and the identity we have proved in the previous paragraph.
If $n$ is even, then $Q(\mathbf y,0) = Q(0,\mathbf y,0)=Q(\mathbf y,0,0)$, again by the identity in the previous paragraph 
and symmetry. Setting $t=0$ in \eqref{oppositepair} gives $Q(\mathbf y,0,0)=Q(\mathbf y)$, since $P(0,0)=1$.

The constant term is $Q(0,\ldots,0)$, which by repeated application of stability equals $Q(\varnothing)=1$.
\end{proof}

For the next lemma, we recall Theorem~1.1(b) by Ishikawa, Okada, Tagawa and
Zeng~\cite{ishi2006}. Let $V^{p,q}(\mathbf t;\mathbf a)$
be the matrix with $p+q$ rows, where row~$i$ is given by
\begin{equation*}
\bigl((t_i^j)_{0\le j<p},\ (a_it_i^j)_{0\le j<q}\bigr).
\end{equation*}
Let $n\ge1$ and $p,q,r,s\ge0$ be integers, and take variables
$t_i,a_i,b_i$ $(1\le i\le2n)$, $z_i,c_i$ $(1\le i\le p+q)$ and
$w_j,d_j$ $(1\le j\le r+s)$. Then
\begin{multline}\label{iotzPfaffianFixedRows}
\pf_{1\le i<j\le2n}\left[
\frac{\det V^{p+1,q+1}(t_i,t_j,\mathbf z;a_i,a_j,\mathbf c)\,
      \det V^{r+1,s+1}(t_i,t_j,\mathbf w;b_i,b_j,\mathbf d)}
     {t_j-t_i}\right]\\
=\frac{\bigl(\det V^{p,q}(\mathbf z;\mathbf c)\bigr)^{n-1}
        \bigl(\det V^{r,s}(\mathbf w;\mathbf d)\bigr)^{n-1}}
       {\displaystyle\prod_{1\le i<j\le2n}(t_j-t_i)}
\,\det V^{n+p,n+q}(\mathbf t,\mathbf z;\mathbf a,\mathbf c)\,
  \det V^{n+r,n+s}(\mathbf t,\mathbf w;\mathbf b,\mathbf d).
\end{multline}
Setting $p=q=r=s=0$ further yields Okada's identity
\begin{equation}\label{iotzPfaffian}
\pf_{1\le i<j\le2n}\left[\frac{(a_j-a_i)(b_j-b_i)}{t_j-t_i}\right]
=\frac{\det V^{n,n}(\mathbf t;\mathbf a)\,\det V^{n,n}(\mathbf t;\mathbf b)}
 {\displaystyle\prod_{1\le i<j\le2n}(t_j-t_i)}.
\end{equation}

\begin{lemma}\label{fixedlistpfaffian}
For $\mathbf y=(y_1,\ldots,y_{2k})$ and 
$\mathbf x=(x_1,\ldots,x_m)$,  we have
\begin{equation*}
\pf_{1\le i<j\le2k}
\left[K(y_i,y_j)\frac{Q(y_i,y_j,\mathbf x)}{Q(\mathbf x)}\right]
=\pf_{1\le i<j\le2k}\bigl[K(y_i,y_j)\bigr]
  \frac{Q(\mathbf y,\mathbf x)}{Q(\mathbf x)}.
\end{equation*}
\end{lemma}

\begin{proof}

We first prove the determinant formula \eqref{fixedlistdeterminant} for $Q(\mathbf z)$
and then use it to put the Pfaffian entries on the left-hand side of the asserted identity into the form
required by the Ishikawa--Okada--Tagawa--Zeng identity \eqref{iotzPfaffianFixedRows}.

For $k\ge1$, write
$\mathbf z=(z_1,\ldots,z_{2k})$, $u_i=u(z_i)$ and $v_i=v(-z_i)$. By setting $s=-z_i$, $t=-z_j$ in \eqref{pfaffiancompatibility}, we obtain
\begin{equation*}
K(z_i,z_j)
=-v_i v_j\,\frac{(u_j/v_j-u_i/v_i)(u_j-u_i)}{u_j^2-u_i^2}.
\end{equation*}
In \eqref{iotzPfaffian} with $n=k$, we set $t_i=u_i^2$, $a_i=u_i/v_i$
and $b_i=u_i$.
The factors $-v_i v_j$ give $(-1)^k\prod_{i=1}^{2k}v_i$ in each
matching. Include $\prod_{i=1}^{2k}v_i$ in the first determinant by
multiplying row $i$ by $v_i$. In both determinants take the columns in
the order $1,k+1,2,k+2,\ldots,k,2k$. Note that taking the same ordering in both determinants make the two signs cancel. The resulting $i$-th rows are
\begin{equation*}
(v_i,u_i,\,v_i u_i^2,u_i^3,\,\ldots,\,v_i u_i^{2k-2},u_i^{2k-1})
\qquad\text{and}\qquad (1,u_i,u_i^2,\ldots,u_i^{2k-1}),
\end{equation*}
respectively. Denote the first determinant by $\Delta_{u,v}(\mathbf z)$.
The second is the Vandermonde determinant in $u_1,\ldots,u_{2k}$. Thus
\begin{equation*}
\mathcal{K}(\mathbf z)
%=(-1)^k\frac{\Delta_{u,v}(\mathbf z)\prod_{1\le i<j\le2k}(u_j-u_i)}
%{\prod_{1\le i<j\le2k}(u_j^2-u_i^2)}
=\frac{(-1)^k\Delta_{u,v}(\mathbf z)}{\prod_{1\le i<j\le2k}(u_i+u_j)}.
\end{equation*}
Dividing by $\prod_{1\le i<j\le2k}
\frac{u_i-u_j}{u_i+u_j}$ gives
\begin{equation}\label{fixedlistdeterminant}
Q(\mathbf z)
=\frac{\Delta_{u,v}(\mathbf z)}{\prod_{1\le i<j\le2k}(u_j-u_i)}.
\end{equation}

\medskip

We now consider the Pfaffian on the left-hand side of the asserted
identity of Lemma~\ref{fixedlistpfaffian}. 
Let $k\ge1$ and first suppose that $m=2h$. Put $u_i=u(y_i)$ and
$v_i=v(-y_i)$. The definition of $\Delta_{u,v}$ and \eqref{pfaffiancompatibility} give
\begin{equation*}
\Delta_{u,v}(y_i,y_j)=v_i u_j-u_i v_j,\qquad
K(y_i,y_j)=-\frac{\Delta_{u,v}(y_i,y_j)}{u_i+u_j}.
\end{equation*}
By \eqref{fixedlistdeterminant} and the preceding formula for $K(y_i,y_j)$,
the $(i,j)$-entry of the Pfaffian on the left-hand side of the asserted
identity of Lemma~\ref{fixedlistpfaffian} is
\begin{equation*}
K(y_i,y_j)\frac{Q(y_i,y_j,\mathbf x)}{Q(\mathbf x)}
=-\frac{\Delta_{u,v}(y_i,y_j)\Delta_{u,v}(y_i,y_j,\mathbf x)}
        {(u_j^2-u_i^2)\Delta_{u,v}(\mathbf x)}
  \prod_{l=1}^{2h}\frac{1}{(u(x_l)-u_i)(u(x_l)-u_j)};
\end{equation*}
note that $\Delta_{u,v}(\mathbf x)\neq0$ since $Q(\mathbf x)$ has constant term $1$ due to Lemma~\ref{stablepfaffianquotient}.

Hence, taking out  factors  from the Pfaffian on the left-hand side of the asserted
identity gives
\begin{equation}\label{eq:pfaffianLemma8}
\frac{(-1)^k}{\Delta_{u,v}(\mathbf x)^k}
 \prod_{i=1}^{2k}\prod_{l=1}^{2h}\frac{1}{u(x_l)-u_i}
 \;\pf_{1\le i<j\le2k}
 \left[\frac{\Delta_{u,v}(y_i,y_j)\Delta_{u,v}(y_i,y_j,\mathbf x)}{u_j^2-u_i^2}\right].
\end{equation}
In \eqref{iotzPfaffianFixedRows} we take $n=k$, $p=q=0$, $r=s=h$ and set
\begin{equation*}
(t_i,a_i,b_i)=\bigl(u_i^2,u_i/v_i,u_i/v_i\bigr),\qquad
(w_j,d_j)=\bigl(u(x_j)^2,u(x_j)/v(-x_j)\bigr).
\end{equation*}
To turn each determinant in \eqref{iotzPfaffianFixedRows} into $\Delta_{u,v}$,
multiply the row for $y_i$ by $v_i$ and the row for $x_j$ by $v(-x_j)$,
then interleave the two column blocks as in the derivation of \eqref{fixedlistdeterminant}.
On the left, each $y_i$ occurs in both determinants of its pair, and each
$x_j$ occurs once per pair. On the right, the row lists are $\mathbf x$,
$\mathbf y$, and $(\mathbf y,\mathbf x)$, with determinant powers $k-1,1,1$.
Thus both sides acquire the row factor $\prod_{i=1}^{2k}v_i^2
\prod_{j=1}^{2h}v(-x_j)^k$.

Interleaving two blocks of $r$ columns takes
$\binom r2$ swaps. The sign exponents are therefore $k\binom{h+1}2$ on the
left and $(k-1)\binom h2+\binom k2+\binom{k+h}2$ on the right.
They differ by $k(k-1)$, which is even, so \eqref{iotzPfaffianFixedRows} gives
\begin{equation*}
\pf_{1\le i<j\le2k}
 \left[\frac{\Delta_{u,v}(y_i,y_j)\Delta_{u,v}(y_i,y_j,\mathbf x)}{u_j^2-u_i^2}\right]
=\frac{\Delta_{u,v}(\mathbf x)^{k-1}\Delta_{u,v}(\mathbf y)
 \Delta_{u,v}(\mathbf y,\mathbf x)}{\prod_{1\le i<j\le2k}(u_j^2-u_i^2)}.
\end{equation*}
By applying \eqref{fixedlistdeterminant}, we obtain that \eqref{eq:pfaffianLemma8} equals
\begin{multline*}
\frac{(-1)^k\Delta_{u,v}(\mathbf y)}{\prod_{1\le i<j\le2k}(u_i+u_j)}
\frac{\Delta_{u,v}(\mathbf y,\mathbf x)}
 {\Delta_{u,v}(\mathbf x)\prod_{1\le i<j\le2k}(u_j-u_i)
  \prod_{i=1}^{2k}\prod_{l=1}^{2h}(u(x_l)-u_i)}\\
=\left(Q(\mathbf y)\prod_{1\le i<j\le2k}\frac{u_i-u_j}{u_i+u_j}\right)
 \frac{Q(\mathbf y,\mathbf x)}{Q(\mathbf x)}
=\pf_{1\le i<j\le2k}\bigl[K(y_i,y_j)\bigr]
 \frac{Q(\mathbf y,\mathbf x)}{Q(\mathbf x)}.
\end{multline*}

For odd $m$, adjoin $x_{m+1}$ and set $x_{m+1}=0$ in the even case
just proved. By Lemma~\ref{stablepfaffianquotient} we may omit the last zero in
$Q(\mathbf x,0)$, $Q(y_i,y_j,\mathbf x,0)$ and $Q(\mathbf y,\mathbf x,0)$.
\end{proof}

\subsection{Writing $\Phi(\mathbf y)$ as a single Pfaffian}

To apply Lemma~\ref{decompose} to  
$\Phi(\mathbf y)$,
we need the same $(i,j)$-entry for every even $J$ containing $i$ and $j$. This entry will 
be denoted by $L_{\mathbf y}(y_i,y_j)$, and 
we provide the formula in \eqref{fixedlistentry}.

Taking $-\mathbf y_J$ as $\mathbf y$ and $\mathbf y$ as $\mathbf x$
in Lemma~\ref{fixedlistpfaffian} gives
\begin{equation}\label{pfaffianOnNegativeSubset}
\pf_{\substack{1\le i<j\le n+1\\i,j\in J}}
\left[K(-y_i,-y_j)\frac{Q(-y_i,-y_j,\mathbf y)}{Q(\mathbf y)}\right]
=\mathcal K(-\mathbf y_J)\,\frac{Q(-\mathbf y_J,\mathbf y)}{Q(\mathbf y)}.
\end{equation}
Recall from Section~\ref{sec:complementary-subsets} that if one matrix gives the
Pfaffian for every even $J$, as required to apply Lemma~\ref{decompose}, then its $(i,j)$-entry must be
\eqref{twoIndexPfaffianEntry}. In the proof of Theorem~\ref{gogcoefficienttheorem}, we use \eqref{pfaffianOnNegativeSubset} to verify that these
entries work. For this purpose, we show now that the quotient of
\eqref{twoIndexPfaffianEntry} by the $(i,j)$-entry on the left of \eqref{pfaffianOnNegativeSubset}
has the form $d_i d_j$.
Multiplying row and column $k$ by $d_k$ for each $k\in J$ then gives the desired
entries and multiplies the Pfaffian by $\prod_{k\in J}d_k$.

Fix $i<j$ and put $I=[n+1]\setminus\{i,j\}$.
Dividing \eqref{twoIndexPfaffianEntry} by the $(i,j)$-entry on the left of
\eqref{pfaffianOnNegativeSubset} gives
\[
\frac{\displaystyle
  \frac{y_i-y_j}{y_i+y_j}\,
  \frac{\mathcal K(\mathbf y_I)}{\mathcal K(\mathbf y)}
  \prod_{\substack{1\le k<l\le n+1\\ k\in\{i,j\}\text{ or }l\in\{i,j\}}}K(y_k,y_l)
  \prod_{k\in I}\bigl(P(y_k,-y_i)P(y_k,-y_j)\bigr)}
 {\displaystyle K(-y_i,-y_j)\frac{Q(-y_i,-y_j,\mathbf y)}{Q(\mathbf y)}}.
\]
We use \eqref{normalizedpfaffianquotient} to write each $\mathcal K$
as $Q$ times the product of $K(y_k,y_l)/Q(y_k,y_l)$ over its pairs.
Since $K(-y_i,-y_j)P(-y_i,-y_j)=(y_i-y_j)/(y_i+y_j)$, the quotient is
\begin{equation*}
\frac{Q(\mathbf y_I)}{Q(-y_i,-y_j,\mathbf y)}
Q(y_i,y_j)P(-y_i,-y_j)
\prod_{\substack{k\in I\\l\in\{i,j\}}}\bigl(Q(y_k,y_l)P(y_k,-y_l)\bigr).
\end{equation*}
Applying \eqref{oppositepair} twice gives
$Q(-y_i,-y_j,\mathbf y)=Q(\mathbf y_I)Q(y_i,-y_i)Q(y_j,-y_j)$.
For the pair $(i,j)$ and for pairs $(k,l)$ with $k\in I$ and $l\in\{i,j\}$,
\eqref{twovariableq} gives
\begin{equation}\label{pairfactoridentities}
Q(y_i,y_j)P(-y_i,-y_j)
 =\frac{P(-y_i,-y_j)}{P(y_i,-y_j)}
   \frac{P(-y_j,-y_i)}{P(y_j,-y_i)},\qquad
Q(y_k,y_l)P(y_k,-y_l)
 =\frac{P(-y_l,-y_k)}{P(y_l,-y_k)}.
\end{equation}
Thus the quotient is the product over $l\in\{i,j\}$ of
\begin{equation}\label{rowcolumnmultiplier}
\frac{1}{Q(y_l,-y_l)}
\prod_{\substack{1\le k\le n+1\\k\neq l}}\frac{P(-y_l,-y_k)}{P(y_l,-y_k)}
=P(y_l,y_l)\prod_{k=1}^{n+1}\frac{P(-y_l,-y_k)}{P(y_l,-y_k)},
\end{equation}
where \eqref{twovariableq} at $(s,t)=(y_l,-y_l)$ gives the equality.

For any even $J$, multiply row and column $l$ of the Pfaffian on the
left of \eqref{pfaffianOnNegativeSubset} by this factor for each $l\in J$.
The resulting
$(i,j)$-entry is \eqref{twoIndexPfaffianEntry} for every even $J$
containing $i$ and $j$.
We write this entry as $L_{\mathbf y}(y_i,y_j)$, where
\begin{equation}\label{fixedlistentry}
L_{\mathbf y}(s,t)=P(s,s)P(t,t)K(-s,-t)
\frac{Q(-s,-t,\mathbf y)}{Q(\mathbf y)}
\prod_{k=1}^{n+1}
\frac{P(-s,-y_k)P(-t,-y_k)}{P(s,-y_k)P(t,-y_k)} .
\end{equation}

We can now apply Lemma~\ref{decompose} to combine the Pfaffians on complementary subsets into a single Pfaffian.

\begin{theorem}\label{gogcoefficienttheorem}
For $n\ge0$ and $\mathbf y=(y_1,\ldots,y_{n+1})$, we have
\begin{equation}\label{independentpfaffian}
\Phi(\mathbf y)=
\frac{Q(\mathbf y)}{\displaystyle\prod_{1\le i<j\le n+1}Q(y_i,y_j)}
\,\pf_{\chi_{\mathrm{odd}}(n)\le i<j\le n+1}
\left[\begin{cases}
\alpha(y_j),&i=0,\\[2pt]
\displaystyle\frac{y_i-y_j}{y_i+y_j}\alpha(y_i)\alpha(y_j)
 -L_{\mathbf y}(y_i,y_j),&i\ge1
\end{cases}\right].
\end{equation}
Moreover, $\Phi(\mathbf y)/\prod_{1\le i<j\le n+1}(y_j-y_i)$
is a symmetric formal power series.
\end{theorem}

\begin{proof}
In the expansion \eqref{originalsubsetseries} of $\Phi(\mathbf y)$, fix a summand indexed by complementary subsets
$I,J$ of $[n+1]$ with $|J|$ even.
As shown in the derivation of \eqref{fixedlistentry}, multiplying row and
column $l$ of the Pfaffian on the left of \eqref{pfaffianOnNegativeSubset}
by \eqref{rowcolumnmultiplier} for each $l\in J$ gives the entries
$L_{\mathbf y}(y_i,y_j)$. Using the left-hand side of
\eqref{rowcolumnmultiplier} and combining the $Q$-factors by
\eqref{complementaryQratio}, we obtain
\begin{equation*}
Q(\mathbf y)\pf_{\substack{i<j\\i,j\in J}}\bigl[L_{\mathbf y}(y_i,y_j)\bigr]
=Q(\mathbf y_I)\mathcal K(-\mathbf y_J)
 \prod_{j\in J}\prod_{\substack{1\le k\le n+1\\k\neq j}}
 \frac{P(-y_j,-y_k)}{P(y_j,-y_k)}.
\end{equation*}
Dividing both sides by $\prod_{1\le k<l\le n+1}Q(y_k,y_l)$ and using
\eqref{pairfactoridentities} gives
\begin{equation}\label{complementaryfactors}
\frac{Q(\mathbf y)\pf\limits_{\substack{i<j\\i,j\in J}}\bigl[L_{\mathbf y}(y_i,y_j)\bigr]}
 {\displaystyle\prod_{1\le i<j\le n+1}Q(y_i,y_j)}
=\frac{Q(\mathbf y_I)\pf\limits_{\substack{i<j\\i,j\in J}}\bigl[K(-y_i,-y_j)\bigr]}
 {\displaystyle\prod_{\substack{1\le i<j\le n+1\\i,j\in I}}Q(y_i,y_j)}
\prod_{\substack{1\le i,j\le n+1\\i\in I,\,j\in J}}P(y_i,-y_j)
\prod_{\substack{1\le i<j\le n+1\\i,j\in J}}P(-y_i,-y_j).
\end{equation}
In \eqref{originalsubsetseries}, combine $\mathcal K(\mathbf y_I)$
with the $P$-factors on $I$. By \eqref{pfaffianquotient},
\eqref{twovariableq} and $K(s,t)P(s,t)=\frac{s-t}{s+t}$, we have
\begin{equation*}
\mathcal K(\mathbf y_I)\prod_{\substack{i<j\\i,j\in I}}P(y_i,y_j)
=Q(\mathbf y_I)\prod_{\substack{i<j\\i,j\in I}}
 \frac{y_i-y_j}{(y_i+y_j)Q(y_i,y_j)}.
\end{equation*}
Combining this identity with \eqref{complementaryfactors} shows that,
after taking out $Q(\mathbf y)/\prod_{1\le i<j\le n+1}Q(y_i,y_j)$,
the summand in \eqref{originalsubsetseries} indexed by $I,J$ is
\begin{equation*}
(-1)^{\sum_{j\in J}j}\left(\prod_{\substack{1\le i\le n+1\\i\in I}}\alpha(y_i)\right)
\prod_{\substack{1\le i<j\le n+1\\i,j\in I}}\frac{y_i-y_j}{y_i+y_j}
\,\pf_{\substack{i<j\\i,j\in J}}\bigl[L_{\mathbf y}(y_i,y_j)\bigr].
\end{equation*}
By \eqref{schurPfaffianBothParities} and the paragraph following it, the
two products over $I$ give the Schur Pfaffian with the row and column
factors $\alpha(y_i)$.

To recover the sign in \eqref{originalsubsetseries}, we use the entries
$-L_{\mathbf y}(y_i,y_j)$ for the Pfaffian on $J$ in Lemma~\ref{decompose}.
Write $|J|=2k$. If the indices start at $0$, the position of each $j\in J$
is $j+1$, so the sum of the positions increases by $2k$ and its parity is unchanged.
Since $\binom{2k+1}{2}=k(2k+1)$, the sign from Lemma~\ref{decompose} is
$(-1)^{\sum_{j\in J}j-k}$. Each matching of $J$ contains $k$ pairs, so
negating the entries contributes $(-1)^k$ and gives the sign
$(-1)^{\sum_{j\in J}j}$ in \eqref{originalsubsetseries}.
When $n$ is even, we set row and column $0$ of the matrix with entries
$-L_{\mathbf y}(y_i,y_j)$ to zero. Thus every term assigning $0$ to $J$
vanishes, and the Schur matrix supplies the $(0,j)$-entry $\alpha(y_j)$.
Lemma~\ref{decompose} now gives \eqref{independentpfaffian}.

It remains to prove that $\Phi(\mathbf y)/\prod_{1\le i<j\le n+1}(y_j-y_i)$
is a symmetric formal power series. We first show that the denominator
$s+t$ cancels in the entry
$\frac{s-t}{s+t}\alpha(s)\alpha(t)-L_{\mathbf y}(s,t)$.
Substituting $K(-s,-t)=(s-t)/((s+t)P(-s,-t))$ into the definition of
$L_{\mathbf y}(s,t)$ in \eqref{fixedlistentry} and cancelling gives the power series
\begin{equation*}
\frac{s+t}{s-t}L_{\mathbf y}(s,t)
=\frac{P(s,s)P(t,t)}{P(-s,-t)}\frac{Q(-s,-t,\mathbf y)}{Q(\mathbf y)}
 \prod_{k=1}^{n+1}\frac{P(-s,-y_k)P(-t,-y_k)}{P(s,-y_k)P(t,-y_k)}.
\end{equation*}
We may now set $t=-s$ and apply \eqref{oppositepair} to the pair $(-s,s)$:
\begin{multline*}
\left.\frac{s+t}{s-t}L_{\mathbf y}(s,t)\right|_{t=-s}
=\frac{P(s,s)P(-s,-s)}{P(-s,s)}\frac{Q(-s,s,\mathbf y)}{Q(\mathbf y)}
  \prod_{k=1}^{n+1}\frac{P(-s,-y_k)P(s,-y_k)}{P(s,-y_k)P(-s,-y_k)}\\
=\frac{P(s,s)P(-s,-s)}{P(-s,s)}
  \frac{P(-s,s)}{P(-s,-s)P(s,s)}
 =1=\alpha(s)\alpha(-s).
\end{multline*}
After factoring $(s-t)/(s+t)$ out of both terms in the entry, the remaining
difference vanishes at $t=-s$ and is therefore divisible by $s+t$.
The difference in the $(i,j)$-entry of the Pfaffian in Theorem~\ref{gogcoefficienttheorem}, for $1\le i<j\le n+1$,
is therefore a power series in $s,t,\mathbf y$.
Keeping the parameters $\mathbf y$ fixed, consider the Pfaffian
\begin{equation*}
\pf_{\chi_{\mathrm{odd}}(n)\le i<j\le n+1}
\left[\begin{cases}
\alpha(z_j),&i=0,\\[2pt]
\displaystyle\frac{z_i-z_j}{z_i+z_j}\alpha(z_i)\alpha(z_j)
 -L_{\mathbf y}(z_i,z_j),&i\ge1
\end{cases}\right].
\end{equation*}
The Pfaffian is antisymmetric in
$\mathbf z=(z_1,\ldots,z_{n+1})$, and hence it is divisible by $\prod_{1\le i<j\le n+1}(z_j-z_i)$.
The quotient is symmetric in $\mathbf z$ and, by \eqref{fixedlistentry}, also in the parameters $\mathbf y$.
Its specialization at $\mathbf z=\mathbf y$ is therefore a symmetric formal power series.
The prefactor $Q(\mathbf y)/\prod_{i<j}Q(y_i,y_j)$ in \eqref{independentpfaffian}
is also a symmetric formal power series by Lemma~\ref{stablepfaffianquotient},
which proves the assertion for $\Phi(\mathbf y)$.
\end{proof}

\subsection{Towards the proof of Corollary \ref{gogmagogequinumerosity}}

To count $(m,n,n)$-Gog triangles, we set $x_1=\cdots=x_n=1$ in
$\Gamma_m(x_1,\ldots,x_n)$. To evaluate this specialization, we need the
value at zero of the quotient in Theorem~\ref{gogcoefficienttheorem}. The following 
lemma shows that we can instead compute a certain coefficient.

We need some notation to state it. For a formal Laurent series $f(\mathbf x)$ with $\mathbf x =(x_1,\ldots,x_n)$, 
let  $\llbracket x_1^{m_1} x_2^{m_2} \cdots x_{n}^{m_n}\rrbracket f(\mathbf x)$ denote the coefficient
of $x_1^{m_1} x_2^{m_2} \cdots x_{n}^{m_n}$ in $f(\mathbf x)$.
Also define the antisymmetrizer as
\begin{equation*}
\asym_{\mathbf x}f(\mathbf x)
=\sum_{\sigma\in\mathfrak S_n}\sgn(\sigma)
f(x_{\sigma(1)},\ldots,x_{\sigma(n)}).
\end{equation*}
Write
$\ct_{\mathbf x}=\ct_{x_1,\ldots,x_n}$ for the constant term in these
variables.

\begin{lemma}\label{minimalalternant}
Let $f$ and $g$ be formal power series in $\mathbf x=(x_1,\ldots,x_n)$.
Then $\asym_{\mathbf x}f$ is divisible by $\prod_{1\le i<j\le n}(x_j-x_i)$,
and the quotient is symmetric. Moreover,
\begin{align*}
\left.\frac{\asym_{\mathbf x}f}{\prod_{1\le i<j\le n}(x_j-x_i)}\right|_{\mathbf x=\mathbf 0}
&=\llbracket x_1^0x_2^1\cdots x_n^{n-1}\rrbracket\asym_{\mathbf x}f
=\ct_{\mathbf x}\left[f(\mathbf x)\prod_{1\le i<j\le n}(x_j^{-1}-x_i^{-1})\right],\\
\llbracket x_1^0x_2^1\cdots x_n^{n-1}\rrbracket g(\mathbf x)(\asym_{\mathbf x}f)
&=g(\mathbf 0)\llbracket x_1^0x_2^1\cdots x_n^{n-1}\rrbracket\asym_{\mathbf x}f.
\end{align*}
In particular, if $f(\mathbf x)$ is antisymmetric, then
\begin{equation*}
\llbracket x_1^0x_2^1\cdots x_n^{n-1}\rrbracket g(\mathbf x)f(\mathbf x)
=g(\mathbf 0)\llbracket x_1^0x_2^1\cdots x_n^{n-1}\rrbracket f(\mathbf x)
=g(\mathbf 0)\left.\frac{f(\mathbf x)}{\prod_{1\le i<j\le n}(x_j-x_i)}\right|_{\mathbf x=\mathbf 0}.
\end{equation*}
\end{lemma}

\begin{proof}
Note that $\asym_{\mathbf x}f$ vanishes at $x_j=x_i$ for $1\le i<j\le n$
and is therefore divisible by the product of the distinct linear factors
$x_j-x_i$. The quotient is symmetric. Expanding the product
as a determinant gives
\begin{equation*}
\prod_{1\le i<j\le n}(x_j-x_i)
=\det_{1\le i,j\le n}[x_j^{i-1}]
=\sum_{\sigma\in\mathfrak S_n}\sgn(\sigma)\prod_{i=1}^n x_{\sigma(i)}^{i-1}.
\end{equation*}
Each term has total degree $0+1+\cdots+(n-1)=\binom{n}{2}$, and only
the identity permutation contributes to the coefficient
\begin{equation*}
\llbracket x_1^0x_2^1\cdots x_n^{n-1}\rrbracket
\prod_{1\le i<j\le n}(x_j-x_i)=1.
\end{equation*}
The coefficient of this monomial in $\asym_{\mathbf x}f$ is therefore the constant term
of the quotient, and multiplication by $g(\mathbf x)$ multiplies this
coefficient by $g(\mathbf 0)$.

To compute the same coefficient from $f(\mathbf x)$, expand $\asym_{\mathbf x}f$ as a signed sum over the permutations $\sigma$ of
$[n]$. In each summand, relabel the variables by $x_j\mapsto x_{\sigma^{-1}(j)}$
to move the permutation from $f$ onto the monomial $\prod_i x_i^{1-i}$.
This preserves the constant term and gives
\begin{multline*}
\llbracket x_1^0x_2^1\cdots x_n^{n-1}\rrbracket\asym_{\mathbf x}f
=\sum_{\sigma\in\mathfrak S_n}\sgn(\sigma)\,\ct_{\mathbf x}\left[
 f(x_{\sigma(1)},\ldots,x_{\sigma(n)})\prod_{i=1}^n x_i^{1-i}\right]\\
=\ct_{\mathbf x}\left[f(\mathbf x)\sum_{\sigma\in\mathfrak S_n}\sgn(\sigma)
 \prod_{i=1}^n x_{\sigma^{-1}(i)}^{1-i}\right].
\end{multline*}
Writing $\tau=\sigma^{-1}$ gives $\sgn(\tau)=\sgn(\sigma)$, so the sum
inside the constant term is
\begin{equation*}
\sum_{\tau\in\mathfrak S_n}\sgn(\tau)\prod_{i=1}^n x_{\tau(i)}^{1-i}
=\det_{1\le i,j\le n}[x_j^{1-i}]
=\prod_{1\le i<j\le n}(x_j^{-1}-x_i^{-1}).
\end{equation*}
For antisymmetric $f(\mathbf x)$ we have $\asym_{\mathbf x}f=n!\,f$, so the final assertion
follows by cancelling $n!$.
\end{proof}

Write \eqref{independentpfaffian} as $\Phi(\mathbf y)=g(\mathbf y)f(\mathbf y)$,
where $f$ is the antisymmetric Pfaffian in \eqref{independentpfaffian} and
$g(\mathbf y)=Q(\mathbf y)/\prod_{1\le i<j\le n+1}Q(y_i,y_j)$.
By Lemma~\ref{stablepfaffianquotient}, $g(\mathbf0)=1$, so the last assertion
of Lemma~\ref{minimalalternant}  gives
\begin{equation*}
\left.\frac{\Phi(\mathbf y)}{\prod_{1\le i<j\le n+1}(y_j-y_i)}
\right|_{\mathbf y=\mathbf0}
=\llbracket y_1^0y_2^1\cdots y_{n+1}^n\rrbracket\Phi(\mathbf y)
=\llbracket y_1^0y_2^1\cdots y_{n+1}^n\rrbracket f(\mathbf y).
\end{equation*}

By the same lemma, the coefficient on the right is obtained by dividing
$f(\mathbf y)$ by the Vandermonde and evaluating at the origin.
The Pfaffian in the proof of Theorem~\ref{gogcoefficienttheorem}
specializes to $f(\mathbf y)$ at $\mathbf z=\mathbf y$, and its quotient
by $\prod_{1\le i<j\le n+1}(z_j-z_i)$ is a power series in $\mathbf z$
and $\mathbf y$. Evaluating that quotient at $\mathbf z=\mathbf y$ and
then at $\mathbf y=\mathbf0$ gives the same value as setting the parameters
$\mathbf y=\mathbf0$ and then $\mathbf z=\mathbf0$. Since $P(s,0)=1$ and
$Q$ is stable, \eqref{fixedlistentry} gives
\begin{equation}\label{transformedkernel}
L(s,t)=L_{\mathbf0}(s,t)=P(s,s)P(t,t)K(-s,-t)Q(-s,-t)
=\frac{s-t}{s+t}
\frac{P(s,s)P(t,t)P(s,t)}{P(-s,-t)P(s,-t)P(-s,t)},
\end{equation}
where the last equality follows from \eqref{twovariableq} at $(-s,-t)$
and the definition of $K$. At $\mathbf y=\mathbf 0$, the $(i,j)$-entry for
$1\le i<j\le n+1$ is called $T_\alpha(z_i,z_j)$, where
\begin{equation}\label{targetkernel}
T_\alpha(s,t)=\frac{s-t}{s+t}\alpha(s)\alpha(t)-L(s,t),\qquad
T_\alpha(s,0)=\alpha(s)-P(s,s).
\end{equation}

Setting the parameters $\mathbf y=\mathbf0$ as in \eqref{targetkernel} and applying
Lemma~\ref{minimalalternant} in the remaining variables $\mathbf z$ gives the following corollary.

\begin{cor}\label{pfaffiancoefficientcorollary}
For $n\ge0$ and $\mathbf y=(y_1,\ldots,y_{n+1})$, we have
\begin{equation}\label{prefactorcoefficient}
\llbracket y_1^0y_2^1\cdots y_{n+1}^n\rrbracket\Phi(\mathbf y)
=
\llbracket y_1^0y_2^1\cdots y_{n+1}^n\rrbracket
\pf_{\chi_{\mathrm{odd}}(n)\le i<j\le n+1}
\left[\begin{cases}
\alpha(y_j),&i=0,\\
T_\alpha(y_i,y_j),&i\ge1
\end{cases}\right].
\end{equation}
\end{cor}

\section{The number of \texorpdfstring{$(m,n,n)$}{(m,n,n)}-Magog triangles}
\label{sec:magog-enumeration}

In this section, we prove the Pfaffian formula in
Theorem~\ref{magogtheorem} for the number of $(m,n,n)$-Magog triangles.
We first use the non-intersecting lattice paths for Magog triangles from
\cite[Section~4.1]{FischerMagog}, after a change of coordinates and reversal
of the paths. The starting points are fixed and the endpoints vary along a
free boundary. Thus the Lindstr\"om--Gessel--Viennot determinant has to be
summed over endpoint heights $0\le h_1<\cdots<h_n\le m+2n-2$. Stembridge's  formula
\cite{Stembridge} is used to transform this sum into a Pfaffian. For $1\le i<j\le n$, its $(i,j)$-entry
is a sum over two heights $0\le h_1<h_2\le m+2n-2$. Summing first over $h_1$
gives the single sum below. We will obtain precisely the same entries
from the bounded Littlewood identity in Section~\ref{sec:proofs}.

\begin{theorem}\label{magogtheorem}
Let $m\ge0$ and $n\ge1$ be integers. The number of $(m,n,n)$-Magog triangles is
\begin{equation*}
\pf_{1-\chi_{\mathrm{odd}}(n)\le i<j\le n}
\left[\begin{cases}
\displaystyle\binom{m+2n-j}{j},&i=0,\\[7pt]
\displaystyle\frac{j-i}{ij}\sum_{k=2j}^{m+2n}k
\binom{k-i-1}{i-1}\binom{k-j-1}{j-1},&i\ge1
\end{cases}\right].
\end{equation*}
Here a binomial coefficient $\binom{k}{l}$ is zero unless $0\le l\le k$.
\end{theorem}

\begin{proof}
We consider families of $n$ non-intersecting lattice paths with north steps
$(0,1)$ and east steps $(1,0)$, starting at $(-j,2j)$ for $0\le j<n$
and ending at distinct points $(0,h)$ with $0\le h\le m+2n-2$.
The endpoint heights increase with the starting points. This is the path
model from \cite[Section~4.1]{FischerMagog}, after a change of coordinates
and reversal of all paths.

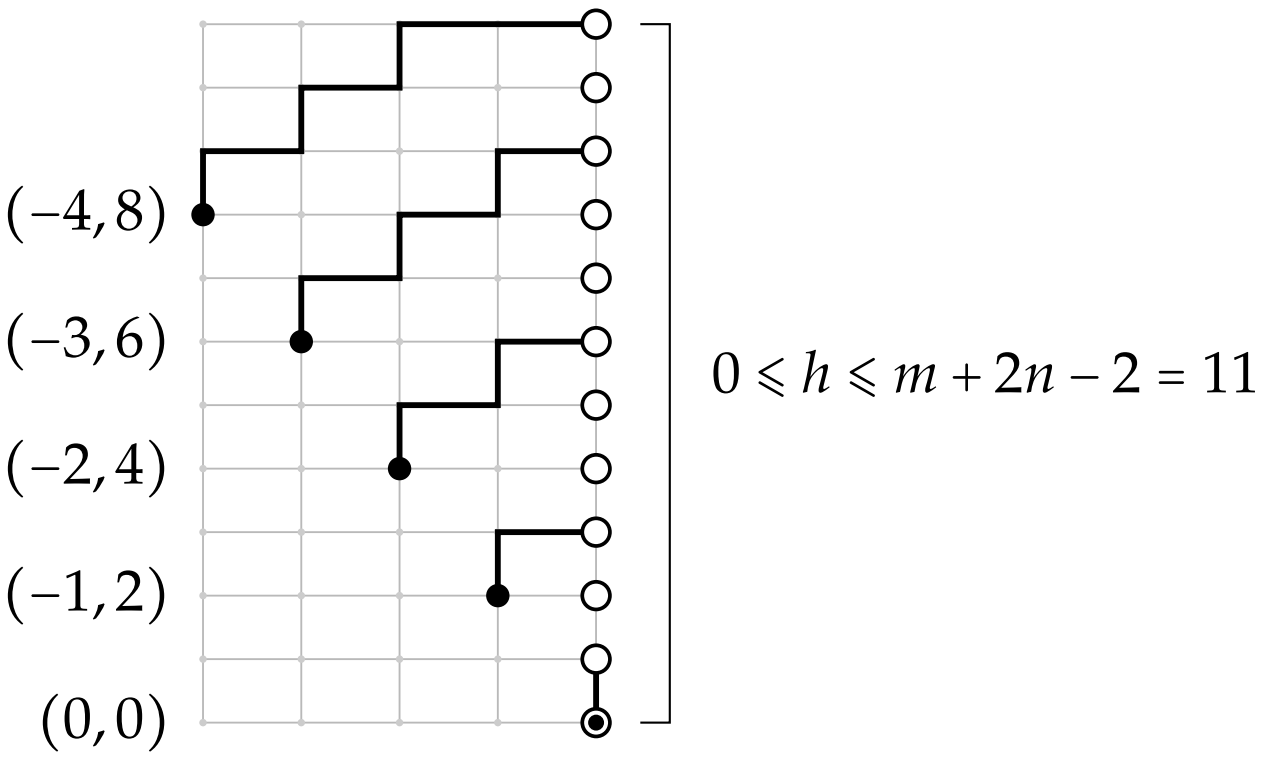
\begin{figure}[htbp]
\centering
\begin{tikzpicture}[x=.65cm,y=.42cm,
  every node/.style={font=\small}]
  \draw[step=1,gray!55,line width=.35pt] (-4,0) grid (0,11);
  \foreach \x in {-4,-3,-2,-1,0}
    \foreach \y in {0,...,11}
      \fill[gray!40] (\x,\y) circle (.7pt);

  % One family of five vertex-disjoint north-east lattice paths.
  \draw[line width=1.1pt] (0,0)--(0,1);
  \draw[line width=1.1pt] (-1,2)--(-1,3)--(0,3);
  \draw[line width=1.1pt] (-2,4)--(-2,5)--(-1,5)--(-1,6)--(0,6);
  \draw[line width=1.1pt]
    (-3,6)--(-3,7)--(-2,7)--(-2,8)--(-1,8)--(-1,9)--(0,9);
  \draw[line width=1.1pt]
    (-4,8)--(-4,9)--(-3,9)--(-3,10)--(-2,10)--(-2,11)--(-1,11)--(0,11);

  % Every admissible endpoint is marked, whether used or not.
  \foreach \h in {0,...,11} {
    \draw[fill=white,line width=.7pt] (0,\h) circle (2.6pt);
  }
  \foreach \x/\y in {-1/2,-2/4,-3/6,-4/8} {
    \fill (\x,\y) circle (2.2pt);
    \node[anchor=east,xshift=-5pt,inner sep=1pt]
      at (-4,\y) {$(\x,\y)$};
  }
  % The origin is both a starting point and an admissible endpoint.
  \fill (0,0) circle (1.5pt);
  \node[anchor=east,xshift=-5pt,inner sep=1pt] at (-4,0) {$(0,0)$};

  \draw[thin] (.45,0)--(.75,0)--(.75,11)--(.45,11);
  \node[anchor=west] at (.95,5.5) {$0\le h\le m+2n-2=11$};
\end{tikzpicture}
\caption{An example of non-intersecting lattice paths corresponding
 to $(m,n,n)$-Magog triangles for $m=3$ and $n=5$}
\label{fig:magogpaths}
\end{figure}

Figure~\ref{fig:magogpaths} shows one such family for $m=3$ and $n=5$.
It corresponds to the $(3,5,5)$-Magog triangle
\[
\begin{array}{ccccccccc}
&&&&3\\
&&&2&&4\\
&&1&&3&&5\\
&1&&2&&4&&6\\
1&&2&&4&&6&&7.
\end{array}
\]
For the path starting at $(-j,2j)$, let
\[
h_1\le h_2\le\cdots\le h_j\le h
\]
be the heights of its $j$ east steps, followed by its endpoint height $h$.
The corresponding $(n-j)$th NE-diagonal of the Magog triangle, from top to
bottom, is
\[
m+n+j-h_1,\ m+n+j-h_2,\ldots,\ m+n+j-h_j,\ m+n+j-h.
\]
For example, the path from $(-2,4)$ in Figure~\ref{fig:magogpaths} has east steps at heights $5$ and $6$
and ends at height $6$. Subtracting $5,6,6$ from $m+n+j=10$ gives the third NE-diagonal
$5,4,4$, read from top to bottom.
The inverse construction recovers the path from these heights,
so this gives the required path model for the Magog triangles.

A path from $(-j,2j)$ to $(0,h)$ has $j$ east steps and $h-2j$ north steps.
Hence its number of choices is
\begin{equation*}
\binom{j+h-2j}{j}=\binom{h-j}{j}.
\end{equation*}
For the Pfaffian formula it is convenient to number the starting point
$(-j,2j)$ by $i=j+1$ and the endpoint $(0,h)$ by $k=h+2$. Thus
\begin{equation*}
1\le i\le n,\qquad 2\le k\le m+2n,
\qquad
\#\{(-i+1,2i-2)\longrightarrow(0,k-2)\}
 =\binom{k-i-1}{i-1}.
\end{equation*}
For prescribed endpoints $2\le k_1<\cdots<k_n\le m+2n$, the
Lindstr\"om--Gessel--Viennot formula therefore gives
\begin{equation*}
\det_{1\le i,j\le n}\left[\binom{k_j-i-1}{i-1}\right].
\end{equation*}
This is the determinant in \cite[Section~4.1, proof of
Theorem~11]{FischerMagog}, with $k=n$ and $P=Q=1$, written in increasing
order of both sets of indices. Reversing the starting points and the
endpoints together gives two factors $(-1)^{\binom n2}$ and hence does not
change the determinant.

It remains to sum this determinant over
$2\le k_1<\cdots<k_n\le m+2n$. Stembridge's Pfaffian formula
\cite[Theorem~3.1 and the following remark]{Stembridge} does precisely this.
For odd $n$, adjoin a first starting point and a first endpoint joined only
to each other. The additional row and column in each determinant have a
single nonzero entry $1$, and the corresponding $(0,j)$-entry of the
Pfaffian is
\begin{equation*}
\sum_{k=2j}^{m+2n}\binom{k-j-1}{j-1}
 =\binom{m+2n-j}{j}.
\end{equation*}
For either parity, the $(i,j)$-entry, $1\le i<j\le n$, is the sum, over endpoint pairs $l<k$,
of the $2\times2$ path determinants for starting points $i,j$ and endpoints $l,k$.
\begin{equation}\label{magogendpointentry}
\begin{aligned}
&\sum_{2\le l<k\le m+2n}
\left(
\binom{l-i-1}{i-1}\binom{k-j-1}{j-1}
-\binom{k-i-1}{i-1}\binom{l-j-1}{j-1}
\right)\\
&\qquad=\sum_{k=2j}^{m+2n}
\left(
\binom{k-i-1}{i}\binom{k-j-1}{j-1}
-\binom{k-i-1}{i-1}\binom{k-j-1}{j}
\right).
\end{aligned}
\end{equation}
To see the equality in \eqref{magogendpointentry}, note that when $k<2j$,
both $\binom{k-j-1}{j-1}$ and $\binom{l-j-1}{j-1}$ vanish since $l<k$.
Thus the sum over $k$ starts at $2j$. For each such $k$, take the factors
independent of $l$ outside the inner sum. The remaining sums over $l$
start at $2i$ and $2j$, respectively, since the corresponding binomial
coefficients vanish below those limits. The hockey-stick identity gives
\begin{equation*}
\sum_{l=2i}^{k-1}\binom{l-i-1}{i-1}=\binom{k-i-1}{i},
\qquad
\sum_{l=2j}^{k-1}\binom{l-j-1}{j-1}=\binom{k-j-1}{j}.
\end{equation*}
Finally,
\begin{multline*}
\binom{k-i-1}{i}\binom{k-j-1}{j-1}
-\binom{k-i-1}{i-1}\binom{k-j-1}{j}\\
=\left(\frac{k-2i}{i}-\frac{k-2j}{j}\right)
\binom{k-i-1}{i-1}\binom{k-j-1}{j-1}
=\frac{k(j-i)}{ij}
\binom{k-i-1}{i-1}\binom{k-j-1}{j-1}.
\end{multline*}
This gives the entries for $1\le i<j\le n$ in Theorem~\ref{magogtheorem} and proves the theorem.
\end{proof}

\section{Proofs of Theorem~\ref{independentlittlewoodtheorem} and Corollary~\ref{gogmagogequinumerosity}}
\label{sec:proofs}

We apply Theorem~\ref{gogcoefficienttheorem} with the functions
in \eqref{gogspecialization}. We first derive
Theorem~\ref{independentlittlewoodtheorem} by expressing its prefactor
and Pfaffian entries in terms of the unbounded sum $\mathcal U$. We then set
$x_1=\cdots=x_n=1$, so that $\Gamma_m(\mathbf1)$ counts $(m,n,n)$-Gog triangles.
Using the coefficient formula of Corollary~\ref{pfaffiancoefficientcorollary} and a quadratic change of variables,
we show that this count is given by the Magog Pfaffian of Theorem~\ref{magogtheorem}.

\subsection{Proof of Theorem~\ref{independentlittlewoodtheorem}}

With $\mathbf y=(y_1,\ldots,y_{n+1})$, substituting
Theorem~\ref{gogcoefficienttheorem} into \eqref{boundedfromphi} and writing out
the Pfaffian entries gives
\begin{equation*}
\Gamma_m(\mathbf x)
=\left.
\frac{\displaystyle Q(\mathbf y)\,\pf\limits_{\chi_{\mathrm{odd}}(n)\le i<j\le n+1}
\left[\begin{cases}
\alpha(y_j),&i=0,\\[3pt]
\displaystyle\frac{y_i-y_j}{y_i+y_j}\alpha(y_i)\alpha(y_j)
 -L_{\mathbf y}(y_i,y_j),&i\ge1
\end{cases}\right]}
 {\displaystyle\prod_{i=1}^{n+1}\alpha(y_i)
  \prod_{1\le i<j\le n+1}\bigl((x_j-x_i)Q(y_i,y_j)\bigr)}
\right|_{y_{n+1}=0}.
\end{equation*}
We now express the prefactor and the Pfaffian entries in terms of $\mathcal U$,
keeping $x_{n+1}$ indeterminate. Dividing row and column $i$ by
$\alpha(y_i)$ for each $1\le i\le n+1$ absorbs the factor
$1/\prod_{i=1}^{n+1}\alpha(y_i)$ and changes the extra row, when
present, into a row of ones. The factor outside the Pfaffian is now
\begin{equation*}
\frac{Q(\mathbf y)}{\displaystyle\prod_{1\le i<j\le n+1}Q(y_i,y_j)}
\,\frac{1}{\displaystyle\prod_{1\le i<j\le n+1}(x_j-x_i)}.
\end{equation*}
To express the first quotient in terms of $\mathcal U$, we use
$K(y_i,y_j)=\rho(x_i,x_j)$ from \eqref{eq:varchange} in \eqref{normalizedpfaffianquotient}.
Since $1/\rho(x_i,x_j)=(1-x_ix_j)\pi(x_i,x_j)/(x_j-x_i)$ by \eqref{rdefinition},
the formula for $\mathcal U$ in \eqref{unboundedpfaffian} gives, for any $I\subseteq[n+1]$,
\begin{equation}\label{concreteq}
\frac{Q(\mathbf y_I)}{\displaystyle\prod_{\substack{i<j\\i,j\in I}}Q(y_i,y_j)}
=\frac{\mathcal V(\mathbf x_I)}{\displaystyle\prod_{\substack{i<j\\i,j\in I}}\rho(x_i,x_j)}
=\mathcal U(\mathbf x_I)\prod_{i\in I}(1-x_i)
 \prod_{\substack{i<j\\i,j\in I}}(1-x_ix_j).
\end{equation}
Taking $I=[n+1]$ in \eqref{concreteq} and separating the factors involving
$x_{n+1}$, we can write the factor outside the Pfaffian as
\begin{equation*}
(1-x_{n+1})\mathcal U(\mathbf x,x_{n+1})
 \frac{\displaystyle\prod_{1\le i<j\le n+1}(1-x_ix_j)}
 {\displaystyle\prod_{1\le i<j\le n}(x_j-x_i)}
 \prod_{j=1}^n\frac{1-x_j}{x_{n+1}-x_j}.
\end{equation*}
Equate the first and last expressions in \eqref{concreteq} for $I=[n+1]$
and for $I=[n]$. Divide the first identity by the second and multiply both sides
by $\mathcal U(\mathbf x)$.
Cancelling the factors $1-x_i$, $1-x_ix_j$ and $Q(y_i,y_j)$ with all indices in $[n]$ gives
\begin{equation*}
(1-x_{n+1})\mathcal U(\mathbf x,x_{n+1})\prod_{j=1}^n(1-x_jx_{n+1})
=\mathcal U(\mathbf x)\,
 \frac{Q(y_1,\ldots,y_n,y_{n+1})}
 {Q(y_1,\ldots,y_n)\displaystyle\prod_{j=1}^n Q(y_j,y_{n+1})}.
\end{equation*}
At $x_{n+1}=1$ we have $y_{n+1}=0$ by \eqref{eq:varchange}.
Stability gives $Q(y_1,\ldots,y_n,0)=Q(y_1,\ldots,y_n)$, and
$Q(y_j,0)=1$ by \eqref{twovariableq}. Hence the left-hand side specializes to
$\mathcal U(\mathbf x)$. The ratios $(1-x_j)/(x_{n+1}-x_j)$
specialize to $1$, so the factor outside the Pfaffian becomes
\begin{equation*}
\mathcal U(\mathbf x)\prod_{1\le i<j\le n}\frac{1-x_ix_j}{x_j-x_i},
\end{equation*}
as in \eqref{independentlittlewood}.

We now express the Pfaffian entries in terms of $\mathcal U$ to obtain the
formula for $\gamma_{ij}^{(m)}$ in Theorem~\ref{independentlittlewoodtheorem}.
For $1\le i<j\le n+1$, the $(i,j)$-entry after the row and column divisions is
\begin{equation}\label{entryafterdivision}
\frac{y_i-y_j}{y_i+y_j}
-\frac{L_{\mathbf y}(y_i,y_j)}{\alpha(y_i)\alpha(y_j)}.
\end{equation}
To isolate $L_{\mathbf y}(y_i,y_j)$ in \eqref{complementaryfactors}, take
$J=\{i,j\}$ and $I=[n+1]\setminus J$. The Pfaffian on the left then equals
$L_{\mathbf y}(y_i,y_j)$, and the factor for the pair $\{i,j\}$ on the right is
$K(-y_i,-y_j)P(-y_i,-y_j)=(y_i-y_j)/(y_i+y_j)$, so \eqref{complementaryfactors} gives
\begin{equation*}
\frac{Q(\mathbf y)}{\displaystyle\prod_{1\le k<l\le n+1}Q(y_k,y_l)}
 L_{\mathbf y}(y_i,y_j)=\frac{y_i-y_j}{y_i+y_j}
 \frac{Q(\mathbf y_I)}{\displaystyle\prod_{\substack{k<l\\k,l\in I}}Q(y_k,y_l)}
 \prod_{\substack{k\in I\\l\in J}}P(y_k,-y_l).
\end{equation*}
Apply \eqref{concreteq} on both sides and cancel the factors $1-x_k$ and
$1-x_kx_l$ with all indices in $I$. This gives
\begin{equation*}
L_{\mathbf y}(y_i,y_j)
=\frac{y_i-y_j}{y_i+y_j}\,
\frac{\mathcal U(\mathbf x_I)}
 {\mathcal U(\mathbf x,x_{n+1})(1-x_i)(1-x_j)(1-x_ix_j)}
 \prod_{\substack{k\in I\\l\in J}}\frac{P(y_k,-y_l)}{1-x_kx_l}.
\end{equation*}
By \eqref{eq:varchange} and \eqref{gogspecialization},
$P(y_k,-y_l)=\pi(x_k,x_l^{-1})$ and $1/\alpha(y_l)=x_l^{m+2n-1}$.
Both terms in \eqref{entryafterdivision} now contain
$(y_i-y_j)/(y_i+y_j)=(x_j-x_i)/(1-x_ix_j)$. Factoring it out gives
\begin{equation*}
\frac{x_j-x_i}{1-x_ix_j}\left(1-
 \frac{(x_ix_j)^{m+2n-1}\mathcal U(\mathbf x_I)}
 {(1-x_i)(1-x_j)(1-x_ix_j)\mathcal U(\mathbf x,x_{n+1})}
 \prod_{\substack{k\in I\\l\in J}}
 \frac{\pi(x_l^{-1},x_k)}{1-x_lx_k}\right),
\end{equation*}
which is $\gamma_{ij}^{(m)}$ in
Theorem~\ref{independentlittlewoodtheorem}.\qed

\subsection{Equinumerosity of Gog and Magog triangles}

The proof of Corollary~\ref{gogmagogequinumerosity} uses two changes of
variables. The substitutions and their inverses are
\begin{equation*}
y_i=\frac{z_i}{2+z_i}\quad\Leftrightarrow\quad z_i=\frac{2y_i}{1-y_i},
\qquad\qquad
w_i=z_i(1+z_i)\quad\Leftrightarrow\quad z_i=\frac{\sqrt{1+4w_i}-1}{2}.
\end{equation*}
Each of these series has zero constant term, so they can be substituted
into a formal power series. Composing the substitutions gives
\begin{equation*}
y(w)=\left.\frac{z}{2+z}\right|_{z=(\sqrt{1+4w}-1)/2}
=\frac{\sqrt{1+4w}-1}{\sqrt{1+4w}+3}.
\end{equation*}

Recall that, by Lemma~\ref{minimalalternant}, any antisymmetric formal power
series $\Psi$ in $\mathbf v=(v_1,\ldots,v_{n+1})$ satisfies
\begin{equation}\label{vandermondequotientcoefficient}
\left.\frac{\Psi(\mathbf v)}{\prod_{1\le i<j\le n+1}(v_j-v_i)}
\right|_{\mathbf v=\mathbf0}
=\llbracket v_1^0v_2^1\cdots v_{n+1}^n\rrbracket\Psi(\mathbf v).
\end{equation}
Substituting $y_i=y(w_i)$, we obtain
\begin{multline}\label{staircasechangeofvariables}
\llbracket y_1^0y_2^1\cdots y_{n+1}^n\rrbracket\Psi(\mathbf y)
=\left.\frac{\Psi(\mathbf y)}{\prod_{i<j}(y_j-y_i)}\right|_{\mathbf y=\mathbf0}
=\left.\frac{\Psi(y(w_1),\ldots,y(w_{n+1}))}
{\prod_{i<j}(y(w_j)-y(w_i))}\right|_{\mathbf w=\mathbf0}\\
=\left.\frac{\Psi(y(w_1),\ldots,y(w_{n+1}))}{\prod_{i<j}(w_j-w_i)}
\prod_{i<j}\frac{w_j-w_i}{y(w_j)-y(w_i)}\right|_{\mathbf w=\mathbf0}\\
=2^{\binom{n+1}{2}}\left.\frac{\Psi(y(w_1),\ldots,y(w_{n+1}))}
{\prod_{i<j}(w_j-w_i)}\right|_{\mathbf w=\mathbf0}
=2^{\binom{n+1}{2}}\llbracket w_1^0w_2^1\cdots w_{n+1}^n\rrbracket
\Psi(y(w_1),\ldots,y(w_{n+1})).
\end{multline}
Here $y(w)=w/2+O(w^2)$, so each of the $\binom{n+1}{2}$ factors
$(w_j-w_i)/(y(w_j)-y(w_i))$ has constant term $2$. We applied
\eqref{vandermondequotientcoefficient} in the $y_i$ in the first equality
and in the $w_i$ in the last.

Second, for an antisymmetric series $\psi(v_i,v_j)$ and any series $\psi_0(v_j)$, set
\begin{equation*}
\Psi(\mathbf v)=\pf_{\chi_{\mathrm{odd}}(n)\le i<j\le n+1}
\left[\begin{cases}
\psi_0(v_j),&i=0,\\
\psi(v_i,v_j),&i\ge1
\end{cases}\right].
\end{equation*}
Then $\Psi(\mathbf v)$ is antisymmetric in $v_1,\ldots,v_{n+1}$.
Each variable occurs in just
one factor of each matching, so
\begin{equation}\label{pfaffianentrycoefficients}
\llbracket v_1^0v_2^1\cdots v_{n+1}^n\rrbracket\Psi(\mathbf v)
=\pf_{\chi_{\mathrm{odd}}(n)\le i<j\le n+1}
\left[\begin{cases}
\llbracket v_j^{j-1}\rrbracket\psi_0(v_j),&i=0,\\
\llbracket v_i^{i-1}v_j^{j-1}\rrbracket\psi(v_i,v_j),&i\ge1
\end{cases}\right].
\end{equation}
In the proof of Corollary~\ref{gogmagogequinumerosity}, we apply this
coefficient formula to the Pfaffian with entries
\begin{equation}\label{normalizedpfaffianentries}
\psi(w_i,w_j)=\frac{T_\alpha(y_i,y_j)}{P(y_i,y_i)P(y_j,y_j)},
\qquad
\psi_0(w_j)=\frac{\alpha(y_j)}{P(y_j,y_j)},
\end{equation}
where $y_i=y(w_i)$.

We therefore need the coefficient of
$w_i^{i-1}w_j^{j-1}$ in $\psi(w_i,w_j)$ and, for even $n$, the
coefficient of $w_j^{j-1}$ in $\psi_0(w_j)$. Some of these coefficients
are easier to compute in the intermediate variables $z_i$. With
$y_i=z_i/(2+z_i)$ and $w_i=z_i(1+z_i)$, the entries in
\eqref{normalizedpfaffianentries} take the form
\begin{align*}
\psi_0(w_j)&=\frac{\alpha(y_j)}{P(y_j,y_j)}=\frac{(1+z_j)^{m+2n+1}}{1+2z_j},\\
\psi(w_i,w_j)
&=\frac{z_i-z_j}{z_i+z_j+z_iz_j}\psi_0(w_i)\psi_0(w_j)
-\frac{w_i-w_j}{w_i+w_j+3w_iw_j-w_i^2w_j^2},
\end{align*}
where the second formula follows from \eqref{transformedkernel} and \eqref{targetkernel}.
The following lemma gives a coefficient formula for any invertible formal
substitution $w=h(z)$. We use part~\textup{(ii)} with $f=1$ for $\psi_0(w_j)$.
In $\psi(w_i,w_j)$ we apply it to the first term,
first in $w_i$ and then in $w_j$. The other summand is already expressed in $w_i,w_j$.

\begin{lemma}\label{coefficientchangeofvariable}
Let $f(z)$ be a formal Laurent series and let $k\in\mathbb Z$.

\textup{(i)} Let $w=h(z)$, where $h(z)$ is a power series
with $h(0)=0$ and $\llbracket z\rrbracket h(z)\neq0$. Then
\begin{equation*}
\llbracket w^k\rrbracket f(h^{-1}(w))
=\llbracket z^k\rrbracket f(z)\,h'(z)\left(\frac{z}{h(z)}\right)^{k+1}.
\end{equation*}

\textup{(ii)} For $w=z(1+z)$, we have
\begin{equation*}
\llbracket w^k\rrbracket\frac{(1+z)^{m+2n+1}}{1+2z}f(z)
=\llbracket z^k\rrbracket(1+z)^{m+2n-k}f(z).
\end{equation*}
\end{lemma}

\begin{proof}
Part \textup{(i)} is the classical Lagrange inversion formula for formal
Laurent series (see \cite[(1.2)]{Kra88} or \cite[(2.1.7)]{Ges16}).

For \textup{(ii)}, take $h(z)=z(1+z)$ and apply \textup{(i)} to
$(1+z)^{m+2n+1}f(z)/(1+2z)$. The factor multiplying $f(z)$ on the right is
\begin{equation*}
\frac{1+2z}{(1+z)^{k+1}}\frac{(1+z)^{m+2n+1}}{1+2z}
=(1+z)^{m+2n-k}.\qedhere
\end{equation*}
\end{proof}

Taking $f=1$ in
Lemma~\ref{coefficientchangeofvariable}\textup{(ii)} gives, for $1 \le j \le n$,
\begin{equation*}
\llbracket w^j\rrbracket\left(\frac{(1+z)^{m+2n+1}}{1+2z}-1\right)
=\llbracket w^j\rrbracket\frac{(1+z)^{m+2n+1}}{1+2z}
=\llbracket z^j\rrbracket(1+z)^{m+2n-j}
=\binom{m+2n-j}{j}.
\end{equation*}
Applying Lemma~\ref{coefficientchangeofvariable}\textup{(ii)}
to the first summand of $\psi(w_i,w_j)$ gives
\begin{multline*}
\llbracket w_i^{i-1}w_j^{j-1}\rrbracket
\frac{z_i-z_j}{z_i+z_j+z_iz_j}
\frac{(1+z_i)^{m+2n+1}}{1+2z_i}\frac{(1+z_j)^{m+2n+1}}{1+2z_j}\\
=\llbracket z_i^{i-1}z_j^{j-1}\rrbracket
\frac{(z_i-z_j)(1+z_i)^{m+2n+1-i}(1+z_j)^{m+2n+1-j}}{z_i+z_j+z_iz_j},
\end{multline*}
where we expand the fraction in $z_i$ with coefficients in Laurent series
in $z_j$.

Expanding the second summand of $\psi(w_i,w_j)$ in $w_i$ gives
\begin{equation*}
\frac{w_j-w_i}{w_i+w_j+3w_iw_j-w_i^2w_j^2}
=\left(1-\frac{w_i}{w_j}\right)\sum_{k\ge0}
\left(-\frac{w_i}{w_j}-3w_i+w_i^2w_j\right)^k.
\end{equation*}
In each monomial the exponent of $w_j$ is at most that of $w_i$, so the
coefficient of $w_i^{i-1}w_j^{j-1}$ vanishes for $i<j$.

\begin{proof}[Proof of Corollary~\ref{gogmagogequinumerosity}]
At $x_1=\cdots=x_n=1$, $\Gamma_m(\mathbf1)$ counts the $(m,n,n)$-Gog
triangles. We evaluate \eqref{boundedfromphi} using
$x_j-x_i=\frac{-2(y_j-y_i)}{(1+y_i)(1+y_j)}$ from \eqref{eq:varchange}.
Each of the $\binom{n+1}{2}$ pairs contributes a factor $(-2)^{-1}$.
The remaining multiplier is
$g(\mathbf y)=\prod_{i=1}^{n+1}\frac{(1+y_i)^n}{\alpha(y_i)}$.
Since $\alpha(0)=1$, we have $g(\mathbf0)=1$. By
Theorem~\ref{gogcoefficienttheorem}, $\Phi$ is antisymmetric.
The second equality below follows from Lemma~\ref{minimalalternant} with
$f=\Phi$ and this choice of $g$.
\begin{multline}\label{gogtargetcoefficient}
\Gamma_m(\mathbf1)
=(-2)^{-\binom{n+1}{2}}\left.\frac{g(\mathbf y)\Phi(\mathbf y)}
 {\displaystyle\prod_{1\le i<j\le n+1}(y_j-y_i)}\right|_{\mathbf y=\mathbf0}
=(-2)^{-\binom{n+1}{2}}
\llbracket y_1^0y_2^1\cdots y_{n+1}^n\rrbracket\Phi(\mathbf y)\\
=(-2)^{-\binom{n+1}{2}}
\llbracket y_1^0y_2^1\cdots y_{n+1}^n\rrbracket
\pf_{\chi_{\mathrm{odd}}(n)\le i<j\le n+1}
\left[\begin{cases}
\alpha(y_j),&i=0,\\
T_\alpha(y_i,y_j),&i\ge1
\end{cases}\right]\\
=(-2)^{-\binom{n+1}{2}}
\llbracket y_1^0y_2^1\cdots y_{n+1}^n\rrbracket
\pf_{\chi_{\mathrm{odd}}(n)\le i<j\le n+1}
\left[\begin{cases}
\displaystyle\frac{\alpha(y_j)}{P(y_j,y_j)},&i=0,\\[6pt]
\displaystyle\frac{T_\alpha(y_i,y_j)}{P(y_i,y_i)P(y_j,y_j)},&i\ge1
\end{cases}\right].
\end{multline}
The third equality follows from Corollary~\ref{pfaffiancoefficientcorollary}.
Dividing row and column $i$ by $P(y_i,y_i)$ for $1\le i\le n+1$ multiplies
the Pfaffian  by $\prod_{i=1}^{n+1}P(y_i,y_i)^{-1}$ and gives
the entries in the last line. Since the Pfaffian is antisymmetric and the
additional factor has constant term $1$, Lemma~\ref{minimalalternant} gives the
last equality.

By \eqref{staircasechangeofvariables}, the last coefficient in
\eqref{gogtargetcoefficient} is $2^{\binom{n+1}{2}}$ times the corresponding
coefficient in the $w_i$. To compare with Theorem~\ref{magogtheorem},
we shift the subscripts of the variables and the row and column indices
down by one, so that $w_i$ has exponent $i$ for $0\le i\le n$.
For even $n$, the extra row and column then have index $-1$.
With $\psi$ and $\psi_0$ as in
\eqref{normalizedpfaffianentries}, we obtain from \eqref{pfaffianentrycoefficients}
\begin{equation*}
\Gamma_m(\mathbf1)=(-1)^{\binom{n+1}{2}}
\pf_{\chi_{\mathrm{odd}}(n)-1\le i<j\le n}
\left[\begin{cases}
\llbracket w_j^j\rrbracket\psi_0(w_j),&i=-1,\\
\llbracket w_i^i w_j^j\rrbracket\psi(w_i,w_j),&i\ge0
\end{cases}\right].
\end{equation*}
Taking the constant term in $w_0$ amounts to setting $w_0=z_0=0$.
The formulas for $\psi_0$ and $\psi$ following \eqref{normalizedpfaffianentries} give
\begin{equation*}
\psi_0(0)=1,\qquad \psi(0,w_j)=1-\psi_0(w_j).
\end{equation*}
For even $n$, the $(-1,0)$-entry is $1$. Add row~$0$ to row~$-1$
and column~$0$ to column~$-1$. For $1\le j\le n$, the $(-1,j)$-entry becomes
$\llbracket w_j^j\rrbracket(\psi_0(w_j)+\psi(0,w_j))
=\llbracket w_j^j\rrbracket 1=0$.
Expanding the Pfaffian along row~$-1$ removes the first two rows and
columns with sign $+1$. For odd $n$, row~$0$ is already the first row.

In either case the matrix now has order $2\lceil n/2\rceil$.
Negating it multiplies its Pfaffian by $(-1)^{\lceil n/2\rceil}$, which
cancels the prefactor since $\binom{n+1}{2}\equiv\lceil n/2\rceil\pmod 2$.
We now use the coefficient calculations following Lemma~\ref{coefficientchangeofvariable}.
For odd $n$, taking $f=1$ in part~\textup{(ii)} gives the $(0,j)$-entry as
\begin{equation*}
-\llbracket w_j^j\rrbracket\psi(0,w_j)
=\llbracket w_j^j\rrbracket(\psi_0(w_j)-1)=\binom{m+2n-j}{j},
\qquad 1\le j\le n.
\end{equation*}
For $1\le i<j\le n$, the coefficient of $w_i^i w_j^j$ in the second summand of
$\psi(w_i,w_j)$ vanishes. The formula for the first summand thus gives
\begin{equation*}
-\llbracket w_i^i w_j^j\rrbracket\psi(w_i,w_j)
=\llbracket z_i^i z_j^j\rrbracket
\frac{(z_j-z_i)(1+z_i)^{m+2n-i}(1+z_j)^{m+2n-j}}{z_i+z_j+z_iz_j}.
\end{equation*}

The denominator is $(1+z_i)(1+z_j)-1$. To recover the sum over endpoint
heights in \eqref{magogendpointentry}, replace $m+2n$ by $k$ in this
coefficient. Subtracting the coefficient for $k-1$ cancels the denominator
and gives, for $k\ge2j$,
\begin{equation*}
\llbracket z_i^i z_j^j\rrbracket
(z_j-z_i)(1+z_i)^{k-i-1}(1+z_j)^{k-j-1}
=\binom{k-i-1}{i}\binom{k-j-1}{j-1}
-\binom{k-i-1}{i-1}\binom{k-j-1}{j}.
\end{equation*}
At $k=2j-1$, the factor $(1+z_j)^{k-j}$ has degree $j-1$ in $z_j$.
Since
\begin{equation*}
\frac{z_j-z_i}{z_i+z_j+z_iz_j}
=\left(1-\frac{z_i}{z_j}\right)
\sum_{l\ge0}(-z_i)^l(1+z_j^{-1})^l,
\end{equation*}
the other factors contribute only nonpositive powers of $z_j$, so the
coefficient at $k=2j-1$ is zero. Summing the differences for $2j\le k\le m+2n$
therefore gives the right-hand side of \eqref{magogendpointentry}.
Thus the Pfaffian for $\Gamma_m(\mathbf1)$
agrees entry by entry with the Pfaffian for the number of $(m,n,n)$-Magog
triangles in Theorem~\ref{magogtheorem}.
\end{proof}

\section{The unbounded numerator and reciprocal pairs}\label{sec:unboundednumerator}

We make two observations about the numerator of the unbounded sum in \eqref{concreteq}.
First, as in the proof of Lemma~\ref{fixedlistpfaffian}, Okada's identity
\eqref{iotzPfaffian} gives a determinantal formula for the Pfaffian in the
unbounded Littlewood identity.
This expresses the numerator as an alternating determinant divided by the Vandermonde product in
$x_1(1-x_1),\ldots,x_n(1-x_n)$. Thus the numerator is a symmetric polynomial
in these variables and is invariant under replacing any one $x_i$ by $1-x_i$.
Second, we use the Pfaffian expression for the numerator at $x_j=x_i^{-1}$
to show that the factor $1-x_ix_j$ cancels in the entry $\gamma_{ij}^{(m)}$
of Theorem~\ref{independentlittlewoodtheorem}.

\begin{prop}\label{unboundednumeratordet}
For $\mathbf x=(x_1,\ldots,x_n)$, $n\ge1$, set $z_i=x_i(1-x_i)$.
We have
\begin{equation}
\mathcal U(\mathbf x)\prod_{i=1}^n(1-x_i)\prod_{1\le i<j\le n}(1-x_ix_j)
=\frac{\det_{\substack{1\le i\le n\\0\le j<n}}
 [z_i^j(1-z_i)^{3\lfloor(n-1-j)/2\rfloor}]}
 {\displaystyle\prod_{1\le i<j\le n}(z_j-z_i)}.
\end{equation}
\end{prop}

\begin{proof}
By \eqref{concreteq} with $I=[n]$, the left-hand side is
\begin{equation*}
\frac{\mathcal V(\mathbf x)}{\displaystyle\prod_{1\le i<j\le n}\rho(x_i,x_j)}.
\end{equation*}
To evaluate this quotient, suppose first that $n=2l$ and set
\begin{equation*}
a_i=\frac{v(-y_i)}{2u(y_i)}-\frac12,\qquad b_i=\frac1{2u(y_i)}.
\end{equation*}
Substituting $y_i=(1-x_i)/(1+x_i)$ and using the formulas for $u$ and $v$
in \eqref{gogspecialization}, we obtain
\begin{equation*}
a_i=\frac1{z_i},\qquad b_i=\frac{(2x_i-1)(2+z_i)}{2z_i}.
\end{equation*}
By \eqref{pfaffiancompatibility}, $\rho(x_i,x_j)=K(y_i,y_j)=(a_j-a_i)/(b_i+b_j)$.
To obtain this entry in Okada's identity~\eqref{iotzPfaffian}, we need $t_j-t_i=b_j^2-b_i^2$.
Since $(2x_i-1)^2=1-4z_i$, we may take
\begin{equation*}
t_i=b_i^2+\frac{27}{4}
=\frac{(1-4z_i)(2+z_i)^2+27z_i^2}{4z_i^2}
=\frac{(1-z_i)^3}{z_i^2}.
\end{equation*}

Interleave the column blocks in both determinants in Okada's identity,
as in the derivation of \eqref{fixedlistdeterminant}, so the two signs cancel.
Since $t_i=b_i^2+27/4$, the entries $t_i^k,b_it_i^k$ in row $i$ of the
second determinant are monic polynomials in $b_i$ of degrees $2k,2k+1$,
respectively. This determinant is therefore $\prod_{i<j}(b_j-b_i)$, and
Okada's identity gives
\begin{equation*}
\frac{\mathcal V(\mathbf x)}{\prod_{i<j}\rho(x_i,x_j)}
=\frac{\det_{1\le i\le n}\bigl[(t_i^k,a_it_i^k)_{0\le k<l}\bigr]}
       {\prod_{i<j}(a_j-a_i)}.
\end{equation*}
Multiply row $i$ of the determinant by $z_i^{n-1}$. The pair of columns
corresponding to $k$ now has entries
\begin{equation*}
z_i^{n-1}(t_i^k,a_it_i^k)
=(1-z_i)^{3k}(z_i^{n-1-2k},z_i^{n-2-2k}),\qquad 0\le k<l.
\end{equation*}
Reversing the columns gives the determinant in the assertion. The sign
of the reversal cancels the sign in
\begin{equation*}
\left(\prod_{i=1}^n z_i^{n-1}\right)\prod_{i<j}(a_j-a_i)
=\prod_{i<j}z_iz_j\left(\frac1{z_j}-\frac1{z_i}\right)
=(-1)^{\binom n2}\prod_{i<j}(z_j-z_i).
\end{equation*}

For odd $n$, set $x_{n+1}=1$ in the equality of the Pfaffian and determinant
quotients just proved for $n+1$ variables.
Since $\rho(x_i,1)=1$ and $\mathcal V(\mathbf x,1)=\mathcal V(\mathbf x)$
by the proof of Theorem~\ref{boundedlittlewood}, we have
\begin{equation*}
\left.\frac{\mathcal V(\mathbf x,x_{n+1})}
  {\displaystyle\prod_{1\le i<j\le n+1}\rho(x_i,x_j)}\right|_{x_{n+1}=1}
=\frac{\mathcal V(\mathbf x)}
  {\displaystyle\prod_{1\le i<j\le n}\rho(x_i,x_j)}.
\end{equation*}
On the determinant side, $z_{n+1}=0$, so the last row is $(1,0,\ldots,0)$.
Expanding along this row and taking $z_i$ out of each remaining row gives
the determinant for $n$ variables with the factor $(-1)^n\prod_{i=1}^n z_i$.
This cancels the extra factors $\prod_{i=1}^n(0-z_i)$ in the Vandermonde product.
\end{proof}

The determinant in Proposition~\ref{unboundednumeratordet} is alternating in
$z_1,\ldots,z_n$, so its quotient by
$\prod_{1\le i<j\le n}(z_j-z_i)$ is a symmetric polynomial in the variables
$z_i=x_i(1-x_i)$.

\bigskip

We now show that the factor $1-x_ix_j$ in the denominator of the entry
$\gamma_{ij}^{(m)}$ in Theorem~\ref{independentlittlewoodtheorem} cancels.
It suffices to show that the term subtracted from $1$ in the parentheses
can be evaluated at $x_j=x_i^{-1}$ and has value $1$ there.
Put $I=[n+1]\setminus\{i,j\}$ and $\mathbf y=(y_1,\ldots,y_{n+1})$, where
$y_k=(1-x_k)/(1+x_k)$. The term subtracted from $1$ is
\begin{equation}\label{gammacorrection}
(x_ix_j)^{m+n}\frac{Q(\mathbf y_I)}{Q(\mathbf y)}
\frac{x_i+x_j-1}{(1-x_i+x_ix_j)(1-x_j+x_ix_j)}
\prod_{k\in I}\frac{(x_k+x_i-1)(x_k+x_j-1)}
{(1-x_i+x_kx_i)(1-x_j+x_kx_j)}.
\end{equation}
This follows from \eqref{concreteq}, \eqref{twovariableq},
\eqref{gogspecialization}, \eqref{eq:varchange} and \eqref{rdefinition}.

At $x_j=x_i^{-1}$ we have $y_j=-y_i$. Applying \eqref{oppositepair} in
Lemma~\ref{stablepfaffianquotient} to $\mathbf y_I$ and to the empty list,
and using \eqref{twovariableq}, we obtain
\begin{equation*}
Q(\mathbf y_I,y_i,-y_i)=Q(\mathbf y_I)Q(y_i,-y_i)
=Q(\mathbf y_I)\frac{x_i+x_i^{-1}-1}{(2-x_i)(2-x_i^{-1})}.
\end{equation*}
Substituting this formula for $Q(\mathbf y)$ in \eqref{gammacorrection},
we see that all factors cancel at $x_j=x_i^{-1}$. The term is thus
$1$, and $1-x_ix_j$ cancels in $\gamma_{ij}^{(m)}$.

Finally, if $x_{2i}=x_{2i-1}^{-1}$ for $1\le i\le\lfloor n/2\rfloor$,
with $x_n=1$ for odd $n$, then repeated application of
Lemma~\ref{stablepfaffianquotient} gives
\begin{equation*}
\left.\frac{\mathcal V(x_1,\ldots,x_{n+1})}
 {\displaystyle\prod_{1\le i<j\le n+1}\rho(x_i,x_j)}\right|_{x_{n+1}=1}
=\frac{\displaystyle\prod_{1\le i<j\le n}\pi(x_i,x_j)}
 {\displaystyle\prod_{i=1}^{\lfloor n/2\rfloor}\pi(x_{2i-1},x_{2i})}.
\end{equation*}
For each reciprocal pair, $\pi(x_{2i-1},x_{2i})$ occurs in both products on
the right. We cancel common factors before specializing.

\section*{AI disclosure}

When ChatGPT Astra was released, we were nearly ready to make public a
30-page manuscript containing results on bounded Littlewood identities for
Robbins polynomials with $u=v=1$ but general $w$. This was an intricate follow-up project of  
\cite{FH2026}.
Theorem~\ref{independentlittlewoodtheorem}
and the proof of the equinumerosity of $(m,n,n)$-Gog and $(m,n,n)$-Magog
triangles were not in that draft.

We supplied the manuscript to ChatGPT and developed several proofs of the
equinumerosity over numerous sessions with ChatGPT Astra~6.0 and
ChatGPT Astra~6.2. We chose the proof presented here because we consider it the
most instructive, in light of its use of a bounded Littlewood identity.
ChatGPT Astra~6.0, Astra~6.2, and Sole~6.2 also assisted in writing the
paper. A few more details are also given in the sketch of proof in Section~\ref{sec:introduction}.
We verified the proof presented here and take full responsibility
for the content of the paper. 

We have also obtained two candidate proofs with the assistance of ChatGPT Astra 6.2 for the equinumerosity
of $(m,n,k)$-Gog and $(m,n,k)$-Magog trapezoids. We will study
these candidates to see what mathematical insights they offer for humans.

\bibliographystyle{alphaurl}
\bibliography{ASMLittlewood}

\end{document}